\documentclass[11pt,a4paper]{article}
\usepackage[T1]{fontenc}
\usepackage{lmodern,microtype}
\usepackage[a4paper,margin=28mm]{geometry}
\usepackage{amsmath,amssymb,amsthm}
\usepackage{needspace}
\usepackage{xcolor}
\usepackage[pdfusetitle,colorlinks=true,linkcolor=blue!45!black,citecolor=blue!45!black,urlcolor=blue!45!black]{hyperref}
\newtheorem{theorem}{Theorem}[section]
\newtheorem{corollary}[theorem]{Corollary}
\newtheorem{lemma}[theorem]{Lemma}
\newcommand{\Ind}{\operatorname{Ind}}

\makeatletter
\renewcommand{\@maketitle}{%
  \begin{center}
    {\Large\bfseries \@title\par}
    \ifx\@author\@empty\else
      \medskip
      {\large\begin{tabular}[t]{c}\@author\end{tabular}\par}
    \fi
  \end{center}}
\makeatother

\title{The critical activity of the lattice hard-core model}
\author{Peter Keevash\thanks{Mathematical Institute,
University of Oxford, Oxford, UK. Email: keevash@maths.ox.ac.uk.
Supported by ERC Advanced Grant 883810.}}
\date{}

\begin{document}
\maketitle

\begin{abstract}
We prove that for every fixed $\varepsilon>0$ and all sufficiently
large $d$, the hard-core model on $\mathbb Z^d$ has multiple Gibbs
measures at every activity $\lambda\ge(e/2+\varepsilon)/d$.
Together with Weitz's uniqueness bound, this gives the asymptotic
critical activity conjectured by Hadas and Peled.
\end{abstract}

\section{Introduction}\label{sec:theorem}

A hard-core configuration, or independent set, on a graph $G$ is a set
$I\subseteq V(G)$ of `occupied' vertices in which no two adjacent vertices are both occupied.
Write $\Ind(G)$ for the family of independent sets. For finite $G$
and activity $\lambda>0$, each $I\in\Ind(G)$ carries weight
$\lambda^{|I|}$, giving the partition function and probability measure
\begin{equation*}
 Z_G(\lambda)=\sum_{I\in\Ind(G)}\lambda^{|I|},
 \qquad
 \mu_{G,\lambda}(I)=\frac{\lambda^{|I|}}{Z_G(\lambda)}.
\end{equation*}

On the nearest-neighbour graph $\mathbb Z^d$, a \emph{Gibbs measure}
at activity $\lambda$ is a probability measure $\gamma$ on
$\Ind(\mathbb Z^d)$ satisfying the Dobrushin--Lanford--Ruelle (DLR)
specification: for every finite $\Lambda\subset\mathbb Z^d$ and
$J\subseteq\Lambda$ we require that for $\gamma$-almost every
exterior configuration $\xi$,
\begin{equation}\label{eq:DLR}
 \gamma(I\cap\Lambda=J \mid I\setminus\Lambda=\xi)
 =\frac{\lambda^{|J|}\,\mathbf 1_{\{J\in\mathcal I_\Lambda(\xi)\}}}
 {\displaystyle\sum_{J'\in\mathcal I_\Lambda(\xi)}\lambda^{|J'|}},
\end{equation}
where $\mathcal I_\Lambda(\xi)=\{J\subseteq\Lambda:J\cup\xi\in\Ind(\mathbb Z^d)\}$.
Thus, given the exterior, the possible occupations in $\Lambda$ have
probabilities proportional to their hard-core weights.
We say that there is \emph{coexistence} if there are at least two
distinct Gibbs measures at the same activity.

\begin{theorem}[Coexistence above the sharp scale]\label{thm:upper}
For every fixed $\varepsilon>0$ there exists $d_0(\varepsilon)$ such that, 
for every integer $d\ge d_0(\varepsilon)$ and every activity
$\lambda\ge\frac{e/2+\varepsilon}{d}$,
the hard-core model on $\mathbb Z^d$ has at least two distinct Gibbs measures.
\end{theorem}

Following Hadas and Peled~\cite[Section~1.2]{HP}, define the upper critical activity by
\[
 \lambda_c^+(d)=\sup\{\lambda>0:\text{there is a unique Gibbs measure on $\mathbb Z^d$ at activity $\lambda$}\}.
\]
This definition makes no assumption that the activities giving
coexistence form an interval. Combining Theorem~\ref{thm:upper} with
the uniqueness result of Weitz~\cite{Weitz} gives the asymptotic
formula conjectured by Hadas and Peled~\cite[Conjecture~1.2]{HP}.

\begin{corollary}[Sharp critical activity]\label{cor:sharp}
$ \lim_{d\to\infty}2d\lambda_c^+(d)=e.$
\end{corollary}

\begin{proof}
As $\mathbb Z^d$ has degree $2d$, Weitz's bound~\cite[Corollary~2.6]{Weitz}
with $b=2d-1$ gives uniqueness up to and including the tree threshold
$\lambda_{\mathrm{tree}}(2d)=(2d-1)^{2d-1}/(2d-2)^{2d}$ for $d\ge2$.
Thus $\lambda_c^+(d)\ge\lambda_{\mathrm{tree}}(2d)$, where
$2d\lambda_{\mathrm{tree}}(2d)\to e$ as $d\to\infty$.
Conversely, Theorem~\ref{thm:upper} gives
$\limsup_{d\to\infty}2d\lambda_c^+(d)\le e+2\varepsilon$ for every
$\varepsilon>0$.
\end{proof}

Dobrushin~\cite{Dobrushin} proved coexistence at sufficiently large
activity for every $d\ge2$. Galvin and Kahn~\cite{GK} showed that
the activity needed for coexistence tends to zero as $d\to\infty$,
obtaining $\lambda_c^+(d)=O(d^{-1/4}(\log d)^{3/4})$.
Peled and Samotij~\cite{PS} improved this to $O(d^{-1/3}(\log d)^2)$.
Hadas and Peled~\cite[Theorem~1.1]{HP} proved coexistence for every
$\lambda>C(\log d)/d$ with an absolute constant $C$. 
We rely on their theorem for these activities and just consider the
remaining range $e/2+\varepsilon\le d\lambda\le C\log d$.

Section~\ref{sec:proof-strategy} explains the main ideas of the proof.
We work on a large torus and compare the weighted numbers of occupied
even and odd sites in two distant blocks. In Part~I we show how
agreement between the blocks gives two distinct Gibbs measures, and
use reflections and a planar Peierls argument to reduce the problem
to a probability estimate on the torus, which is proved in Part~II.
The main difficulty is to relate a comparison of free energies on the
whole torus to differences in the behaviour of nearby sites.

\subsubsection*{Chronology of ideas and the use of AI}
These results were found in a collaboration started in June 2026 between the author and various versions of ChatGPT,
to which both the author and the AI contributed significant ideas. Since finding the first version of the proof, 
I have devoted significant effort towards simplifying it and improving its exposition and motivation.
In the spirit of cooperative academic progress, I allow ChatGPT to train on my chats, 
so it is possible that our results may be subsequently obtained from minimal prompting.
The mathematical choices and organisation of the high-level exposition are due to the author.
Much of the detailed writing in this version of the paper is AI-generated,
with the intention of replacing it by human exposition in a subsequent version.

\section{Proof strategy}\label{sec:proof-strategy}

Suppose we are told which parity has more occupied sites in a block
far from the origin. How much does this tell us about the occupations
near the origin? We shall show that on a large even torus, although
either parity is equally likely to be favoured in a given block, two
distant blocks are very likely to favour the same parity. Here we use
suitable weights in comparing the occupation counts. This agreement
will enable us to construct two distinct Gibbs measures on $\mathbb Z^d$.

In Part~I we reduce distant agreement to a probability estimate for
neighbouring blocks. If two distant blocks fail to agree, there must
be a separating chain of failures of agreement between neighbours.
A planar Peierls argument and reflections reduce the problem to
estimating the probability that, in a fixed partition of the blocks
into neighbouring pairs, agreement fails in every pair.
The significance of this reduction is that the event now imposes
constraints throughout the torus. This allows us to use a comparison
of free energies in Part~II. Two questions guide the argument.

\emph{Why should there be an advantage to favouring one parity?}
We consider trial laws in which we vary the occupation density on
one parity, leaving the occupations on the other parity to follow
the hard-core conditional law. A change of curvature in the resulting
free-energy bound explains both the advantage of favouring one
parity and the appearance of the constant $e/2$.

\emph{Why should different regions favour the same parity?}
Here we exploit the positive interaction between occupations of sites
of the same parity. One can see the origin of this interaction by
considering two sites with a common neighbour. Occupying the first forces
their common neighbour to be vacant, removing a possible obstruction
to occupying the second. A switching argument will enable us to
quantify this interaction even at considerably greater distances.

The main difficulty is to connect these two arguments. The free-energy
comparison concerns the whole torus, whereas our lower bound on the
interaction decreases rapidly with distance. 

\subsection{Occupation of both parities}\label{subsec:strategy-both}

Write $E$ and $O$ for the sites $x$ with $\sum_{j=1}^d x_j$ even and odd, respectively.
A key ingredient in the argument of Hadas and
Peled~\cite[Corollary~1.3 and Section~13]{HP} is that at sufficiently high
activity almost all occupied sites on a torus of side length six
belong to one parity. At activity $\lambda=q/d$
with $q>0$ fixed, \emph{both} parities typically contain a positive
fraction of the occupied sites.
To see this, let $I$ have the hard-core law $\mu_L$ on
$T_L=(\mathbb Z/L\mathbb Z)^d$ with $L\ge4$ even. Write $N=L^d$ and
$p=\lambda/(1+\lambda)$. A site is \emph{available} if all its
neighbours are vacant. Let $Y_P$ count the available sites of
parity $P\in\{E,O\}$. Given $I\cap P$, the available sites of the other parity
are occupied independently with probability $p$. Hence
\[
 \mathbb E[Y_P\mid I\cap P]\ge\tfrac N2(1-p)^{2d},
 \qquad \operatorname{Var}(Y_P\mid I\cap P)=O(Nd^2).
\]
Indeed, given $I\cap P$, each site of $P$ is available with
probability at least $(1-p)^{2d}\to e^{-2q}$, and availability
indicators are independent for sites with no common neighbour.
Each site shares a neighbour with at most $2d^2$ other sites.
Thus $Y_P\ge e^{-2q}N/4$ with probability
$1-o(1)$ by Chebyshev's inequality. Given $I\setminus P$, we have
$|I\cap P|\sim\operatorname{Bin}(Y_P,p)$. As $p\sim q/d$, a second
application of Chebyshev's inequality shows that with probability
$1-o(1)$ both occupation counts are of order $N/d$.
Thus at the scale of Theorem~\ref{thm:upper} we need to distinguish
the two parities even when their occupation counts are of the same order.

\subsection{From distant agreement to complete repetitions}
\label{subsec:strategy-agreement}

We now take $e/2+\varepsilon\le d\lambda\le C\log d$
and $L=12m$ with $m$ a positive integer, with all estimates as
$d\to\infty$ uniform in $\lambda,L$ in this range.
Following Hadas and Peled~\cite[Section~13.2]{HP}, we use blocks
$3b+\{0,1,2,3\}^d$ with $b\in(\mathbb Z/(L/3)\mathbb Z)^d$,
dividing the weight of each site equally among the blocks containing
it. Write $M_b$ for the weighted number of occupied even sites minus
the weighted number of occupied odd sites in block $b$. We say that
$b$ favours the even parity if $M_b>0$ and the odd parity if $M_b<0$.
If $M_b=0$ there is a tie. Two blocks $b,c$ \emph{agree} if they
favour the same parity, i.e. if $M_bM_c>0$.

We aim to show that the blocks at $0$ and $s_L=(m,m,0,\ldots,0)$
agree with probability at least $99/100$. Reflection through the
middle of the distant block in one coordinate exchanges its two
nonzero signs. Thus the agreement bound gives each sign probability
at least $99/200$. Conditioning on either sign gives the same sign
at the origin with probability at least $1-2/99$.
As $L\to\infty$ with $d$ fixed, the distant block escapes every fixed
finite set, leaving the Gibbs specification there unchanged. The two
subsequential limits are Gibbs measures
distinguished by the sign of $M_0$ (Section~\ref{sec:outer-DLR}).

Hadas and Peled discard blocks with substantial minority occupation
or too little weighted occupation on a face. Their conditions ensure
that neighbouring retained blocks agree. Here we estimate the
probability of failure of agreement directly for a pair of neighbouring
blocks, called a \emph{domino}. Call the corresponding edge bad if
$M_bM_c\le0$ and good otherwise. We include ties since a path of
signs $+,0,-$ changes sign without ever having opposite nonzero
signs on an edge.

\paragraph{The planar Peierls argument.}
The blocks at $0,s_L$ are opposite corners of the square of indices
$(u,v,0,\ldots,0)$ with $0\le u,v\le m$. If they fail to agree,
bad edges meet every path between them. The edge boundary of the
set reachable from $0$ by good edges then contains a chain of
distinct bad edges joining the two boundary paths from $0$ to $s_L$.
Consecutive edges of the chain lie on a common unit square
(Section~\ref{sec:outer-agreement}).

The number of such chains of length $k$ is $O(k6^k)$ uniformly in $d,L$.
Indeed, at the midpoint $(u,v)$ of an edge the difference $u-v$ is
positive on the boundary path via $(m,0)$ and negative on the other.
It changes by at most one per step, so only the first or last $k-1$
edges of the first path can start the chain. There are at most six
choices for each subsequent edge. Thus, writing $\mathcal C_S$ for
the event that all edges of $S$ are bad, it suffices by a union bound
to show that $\mu_L(\mathcal C_S)\le\rho^{|S|}$ for every set $S$ of
edges of the square and a sufficiently small absolute $\rho>0$.

\paragraph{Reflecting dominoes.}
To handle dependence between overlapping events we reflect both
blocks of a domino together.
Group the edges $\{b,b+e_j\}$ of the block torus by direction $j$ and
the parity of $b_j$, where $e_j$ is the $j$th unit vector. Each group
is a perfect matching since $L/3$ is even. Only two directions occur
in the square, so some matching $\mathcal D$ contains at least $|S|/4$
edges of $S$. Its dominoes form a regular array of closed boxes of
side length six in direction $j$ and three in the other directions.
Reflection in a common face exchanges neighbouring dominoes and carries the
bad-edge event of one to that of the other.

For $T\subseteq\mathcal D$ the chessboard inequality gives
\(
 \mu_L(\mathcal C_T)\le
 \mu_L(\mathcal C_{\mathcal D})^{|T|/|\mathcal D|}.
\)
Cut along opposite planes between layers of dominoes. Given the
occupations on the planes, let $p_\pm$ be the probabilities that
the prescribed dominoes in the respective halves are bad.
Conditional independence of the open halves gives
$\mu_L(\mathcal C_T)=\mathbb E[p_+p_-]$. By reflection,
$\mathbb E[p_\pm^2]$ is the probability obtained by copying the
prescriptions of that half into the other. Cauchy--Schwarz gives
a geometric mean bound. The same bound holds for the ratio of the two
sides of the chessboard inequality since the reflected prescriptions
have total size $2|T|$. If $T$ maximises the ratio, so do both
reflected prescriptions.

Starting with one prescribed domino in a nonempty maximiser, we can
enlarge a rectangle of prescribed dominoes until it fills the array.
Indeed, if the rectangle occupies $k<n$ consecutive layers in a
direction with $n$ layers, cut just beyond its last layer and copy
the preceding half. The last $\min\{k,n/2\}$ layers of the rectangle
and their reflections give $\min\{2k,n\}$ layers in another maximiser.
For the full array the ratio is one (Section~\ref{sec:outer-chessboard}).

Our main estimate, Theorem~\ref{thm:repetition}, bounds the probability
of the \emph{complete repetition} $\mathcal C_{\mathcal D}$ by
$e^{-aN}$ with $a=e^{-d^{3/4}}$. Even this small rate per site
suffices. Since $|\mathcal D|=N/(2\cdot3^d)$, we get a factor
$e^{-2a3^d}$ per prescribed domino. This tends to zero, so taking
$T=S\cap\mathcal D$ gives the required bound on $\mu_L(\mathcal C_S)$.

\paragraph{What a frequent repetition would imply.}
Suppose now that $\mu_L(\mathcal C_{\mathcal D})>\exp(-Ne^{-d^{3/4}})$.
The smallness of $a$ allows us to condition on $\mathcal C_{\mathcal D}$
with a loss in free energy of less than $aN$
(Section~\ref{subsec:strategy-mean}), negligible on the scale
$N\log(1+\lambda)$. We would thus have a law of nearly maximal
free energy in which every domino of $\mathcal D$ is bad.

Part~II derives a contradiction by finding a subevent
$B\subseteq\mathcal C_{\mathcal D}$ and an event $\mathcal E$ such that
\[
 \mu_L(B)\ge\exp(-2Ne^{-d^{3/4}}),\qquad
 \mu_L(\mathcal E\mid B)\ge4/5,\qquad
 \mu_L(\mathcal E)\le\exp(-Ne^{-d^{2/3}}).
\]
These bounds are incompatible since $\mu_L(\mathcal E)\ge(4/5)\mu_L(B)$
and $N\ge12^d$.

What should $\mathcal E$ detect? Here it is important to distinguish
two kinds of variation. If even sites were more likely to be occupied
throughout the torus, occupation probabilities could be nearly
constant on each parity separately. Such a difference \emph{between}
the parities is quite compatible with distant agreement. If different
regions favoured different parities, we would expect substantial
differences even between sites of the \emph{same} parity.
We shall choose $B$ so that in many dominoes the conditional
probabilities of being available given $B$ vary substantially
\emph{within} a parity. The event $\mathcal E$ will detect many such
differences between nearby sites in a single configuration.

\subsection{Mean availability and the constant \texorpdfstring{$e/2$}{e/2}}
\label{subsec:strategy-mean}

Why study availability? Under $\mu_L$, conditioning on the occupations
of the opposite parity gives
$\mu_L(x\in I)=p\,\mu_L(x\text{ is available})$.
Thus availability measures occupation on a scale on which we can
see differences of constant order even as $p\to0$. We shall recover
this relation approximately, on average over the sites, after
conditioning on $B$.

Our first objective is a lower bound on mean availability valid for
\emph{every} event $B$ with $\mu_L(B)\ge\exp(-2Ne^{-d^{3/4}})$.
Write $\nu=\mu_L(\,\cdot\mid B)$, let $a_x$ be the probability under
$\nu$ that $x$ is available, and put $\bar a=N^{-1}\sum_x a_x$.

What is the natural symmetric value to compare with $\bar a$?
Let $P_x$ be the parity class of $x$ and $S_x$ the number of its
available neighbours. Under the original law $\mu_L$, given $I\cap P_x$,
these $S_x$ neighbours are occupied independently with probability $p$.
Thus, writing $s=d\log(1+\lambda)$ and $f_s(u)=e^{-2su}$, we have
\[
 \mu_L(x\text{ is available}\mid I\cap P_x)
 =(1-p)^{S_x}=f_s(S_x/(2d)).
\]
If all availability probabilities were equal to $a$ and we could
replace $S_x/(2d)$ by its mean $a$ in this formula, we would get
$a=f_s(a)$. Let $a_*$ be the unique solution in $[0,1]$. We shall
show that for some $\delta_\varepsilon>0$,
\begin{equation}\label{eq:strategy-excess}
 \bar a\ge a_*+\delta_\varepsilon.
\end{equation}

\paragraph{A trial law.}
For a law $\pi$ on $\Ind(T_L)$ define its free energy by
$\mathcal F_\lambda(\pi)=H(\pi)+(\log\lambda)\mathbb E_\pi|I|$,
where $H(\pi)=-\sum_I\pi(I)\log\pi(I)$ is the entropy of $\pi$.
The Gibbs variational identity~\eqref{eq:gibbs-variation} gives
\[
 \mathcal F_\lambda(\pi)\le\log Z_{T_L}(\lambda)
 =\mathcal F_\lambda(\nu)+\log\frac1{\mu_L(B)}.
\]
The loss from conditioning is $o(N\log(1+\lambda))$. We bound
$\mathcal F_\lambda(\nu)$ from above in terms of $\bar a$ and find
a trial law whose free energy would exceed this bound by more than
the loss if $\bar a$ were close to or below $a_*$.

For $0\le u\le1$ let $\tau_{P,u}$ occupy sites of one parity $P$
independently with probability $pu$, then occupy the available sites
off $P$ independently with probability $p$. In units of $p$ the
occupation probabilities on and off $P$ are respectively $u$ and
$(1-pu)^{2d}=f_s(u)+o(1)$, since $d\lambda^2=o(1)$. The two leading
terms agree at $u=a_*$. Increasing $u$ raises the density on $P$
and lowers it off $P$, so by varying $u$ about $a_*$ we can favour
either parity.

Given the occupations on $P$, if $k$ sites off $P$ are available
then their partition function is $(1+\lambda)^k$. By the Gibbs
variational identity, the hard-core conditional law maximises their
contribution to the free energy, giving $k\log(1+\lambda)$.
Decreasing $u$ reduces the contribution from $P$ but makes more
sites available off $P$.

Writing $h(t)=-t\log t-(1-t)\log(1-t)$ for binary entropy, the
contribution from $P$ after division by $N\log(1+\lambda)$ is
\[
 \frac{h(pu)+pu\log\lambda}{2\log(1+\lambda)}
 =\tfrac12u(1-\log u)+O(\lambda).
\]
Off $P$ the probability of availability is
$(1-pu)^{2d}\ge(1-p)^{2du}=f_s(u)$ by concavity of the logarithm.
This gives the lower bound in the comparison of Section~\ref{subsec:mean-excess},
\[
 \max_{0\le u\le1}\Psi_s(u)-\lambda
 \le\frac{\log Z_{T_L}(\lambda)}{N\log(1+\lambda)}
 \le G(\bar a)+\lambda,
\]
where
\[
 \Psi_s(u)=\tfrac12\bigl[u(1-\log u)+f_s(u)\bigr],\qquad
 G(u)=\tfrac12\bigl[u(1-\log u)+u\bigr].
\]

For the upper bound we use the entropy inequality
$H(\nu)\le-\mathbb E_\nu\log\tau_{P,u}(I)$ for $u>0$.
We choose $u=\bar a$ to match the mean occupation count on $P$
after averaging over the two choices of $P$.
On $P$ the logarithm of the product probability is affine in
$|I\cap P|$. Averaging $\mathbb E_\nu|I\cap P|$ over $P=E,O$
gives $\mathbb E_\nu|I|/2$, close to the trial mean $Np\bar a/2$ by
Lemma~\ref{lem:conditioning}. Thus the contribution from $P$ agrees
with the trial contribution up to a small error. Off $P$ we again get
$\log(1+\lambda)$ per available site, and the expected number of such
sites averages to exactly $N\bar a/2$. This explains the second
term in $G(\bar a)$.

\paragraph{The change of curvature.}
The map $f_s$ takes the availability on one parity to the predicted
availability on the other. Applying it twice brings us back to the
first parity, and this same operation governs the effect of varying $u$.
Indeed, for $0<u<1$,
\[
 \Psi_s'(u)=\tfrac12\log\frac{f_s(f_s(u))}{u},\qquad
 \Psi_s''(a_*)=\frac{f_s'(a_*)^2-1}{2a_*}
             =\frac{(2sa_*)^2-1}{2a_*}.
\]
Thus $\Psi_s'(a_*)=0$, and since $(2sa_*)e^{2sa_*}=2s$, the curvature
is positive precisely when $s>e/2$. In our range
$s=d\lambda+o(1)\ge e/2+\varepsilon/2$, so $a_*$ is a strict local
minimum of $\Psi_s$. Varying $u$ gives a strict gain over
$\Psi_s(a_*)=G(a_*)$. The gain is uniform by continuity on compact
intervals, since $\Psi_s(0)=1/2$ and $G(a_*)\to0$ as $s\to\infty$.
As $\lambda=o(1)$ and $G$ is increasing and uniformly continuous on
$[0,1]$, this proves \eqref{eq:strategy-excess}.

\subsection{Choosing the conditioning event \texorpdfstring{$B$}{B}}
\label{subsec:strategy-conditioning}

Recall from Section~\ref{subsec:strategy-agreement} that to obtain a
contradiction we seek
$B\subseteq\mathcal C_{\mathcal D}$ with
$\mu_L(B)\ge\exp(-2Ne^{-d^{3/4}})$. The excess
\eqref{eq:strategy-excess} then holds automatically. We want to
use the signs in each domino and also to replace neighbourhood
counts by their conditional means.

Why do we need to control fluctuations? 
With no conditioning, translation invariance gives  $a_x=\bar a$ everywhere despite
\eqref{eq:strategy-excess}. Then $S_x/(2d)$ has mean $\bar a$, yet
$\mathbb E_{\mu_L}f_s(S_x/(2d))=\bar a$ and $f_s(\bar a)<a_*$.
Thus replacing the count by its mean loses the entire excess.
As $f_s$ is $2s$-Lipschitz, Cauchy--Schwarz gives
\(
 \delta_\varepsilon\le \bar a-f_s(\bar a)
 \le 2s\sqrt{\operatorname{Var}_{\mu_L}(S_x/(2d))}.
\)

We shall condition so as to suppress these fluctuations between
configurations at a fixed site while retaining the excess. The excess
will then force differences in availability probabilities between sites.

\paragraph{Fixing the signs.}
On $\mathcal C_{\mathcal D}$ we can order the blocks of each domino
as $b,c$ with $M_b\le0\le M_c$. The order may depend on the
configuration. In fact each $M_b$ has mean zero given
$\mathcal C_{\mathcal D}$ by symmetry (Section~\ref{sec:rarity}).
Further conditioning to control the neighbourhood counts could
destroy that symmetry. Fixing the orders ensures that the inequalities
$\mathbb E_\nu M_b\le0\le\mathbb E_\nu M_c$ survive any such conditioning.
We choose the most probable of the $2^{|\mathcal D|}$ prescriptions
and call its event $F$.

\paragraph{Controlling neighbourhood counts.}
Within $F$ we want to approximate the whole vector $(S_x/(2d))_x$
with small mean square error. Specifying approximate values separately
at each site would give far too many choices. The key is that we are
approximating the result of averaging. Write $A_x$ for the availability
indicator, so
$S_x/(2d)=(\mathcal K A)_x$, where $\mathcal K$ averages over the
$2d$ neighbours. In the norm $\|v\|_2^2=N^{-1}\sum_x|v_x|^2$ we have
$\|A\|_2\le1$. Thus we can discard the components of $\mathcal K A$
in the eigenspaces of the symmetric operator $\mathcal K$ with
eigenvalues of absolute value at most $\tfrac12d^{-1/10}$. The norm
of the discarded part is at most $\tfrac12d^{-1/10}$.

The remaining subspace $V$ has dimension at most $Ne^{-cd^{4/5}}$
for some $c>0$. Indeed, each retained eigenvalue contributes at least
$(\tfrac12 d^{-1/10})^{2k}$ to $\operatorname{tr}(\mathcal K^{2k})$.
Dividing the trace by $N$ gives the probability that a simple random
walk returns after $2k$ steps. Since $L$ is even, a return
requires an even number of steps in each coordinate. Thus the steps
can be paired so that the two steps in each pair use the same
coordinate. There are at most $(2k)^k$ pairings, and a fixed pairing
has probability $d^{-k}$ of matching coordinates. Hence
\[
 \frac{\dim V}{N}
 \le (2d^{1/10})^{2k}\frac1N\operatorname{tr}(\mathcal K^{2k})
 \le (2d^{1/10})^{2k}(2k/d)^k
 =\left(\frac{8k}{d^{4/5}}\right)^k.
\]
Taking $k=\lfloor d^{4/5}/16\rfloor$ gives the asserted bound
(Section~\ref{subsec:count-cover}).

By volume comparison we can cover the unit ball of this subspace
by balls of radius $\tfrac12d^{-1/10}$ with the logarithm of their
number at most $O(Ne^{-cd^{4/5}}\log d)=o(Ne^{-d^{3/4}})$. Since
$\|\mathcal K A\|_2\le1$, some centre is within $d^{-1/10}$ of
$\mathcal K A$. We choose a centre $v$ maximising the probability of
\[
 B=F\cap\left\{\frac1N\sum_x
        \left(\frac{S_x}{2d}-v_x\right)^2\le d^{-1/5}\right\}.
\]
These events cover $F$. Since $|\mathcal D|=N/(2\cdot3^d)$, the two
choices together give $\mu_L(B)\ge\mu_L(\mathcal C_{\mathcal D})
\exp(-o(Ne^{-d^{3/4}}))$, as required.

\paragraph{The effect of conditioning.}
From now on $\nu=\mu_L(\,\cdot\mid B)$ for this choice of $B$.
Write $m_x=(2d)^{-1}\sum_{y\sim x}a_y=\mathbb E_\nu[S_x/(2d)]$.
Taking expectations in the definition of $B$ gives
$N^{-1}\sum_x\operatorname{Var}_\nu(S_x/(2d))\le d^{-1/5}$.
The Lipschitz bound and Cauchy--Schwarz therefore give
$N^{-1}\sum_x\mathbb E_\nu|f_s(S_x/(2d))-f_s(m_x)|\le2s d^{-1/10}=o(1)$.

We also need to know how much conditioning changes the resampling
identities. Under $\mu_L$ the differences
$\mathbf1_{\{x\in I\}}-pA_x$ and $A_x-f_s(S_x/(2d))$ have mean zero
given the occupations on the opposite parity and on $P_x$,
respectively. For $\rho(B)=N^{-1}\log(1/\mu_L(B))$, the absolute
values of their means under $\nu$, averaged over $x$, are at most
$\sqrt{\rho(B)}$ and $2d\sqrt{\rho(B)}$, respectively.

How can we control these errors even when $B$ is exponentially
unlikely? Sum either difference over one parity, choosing signs so
that the means under $\nu$ add without cancellation. These signs
depend on the law $\nu$ and are fixed before sampling. Let $Y$ be
the resulting signed sum, dividing by $2d$ in the second case since
one occupation can affect $2d$ availability indicators.
For a sum over $P$, fix the occupations off $P$ in the first case
and on $P$ in the second. Under $\mu_L$ the remaining occupations
are then independent, $Y$ has mean zero and changing one occupation
alters $Y$ by at most one. Applying bounded differences and averaging
over the fixed occupations gives $\mathbb E_{\mu_L}e^{tY}\le e^{Nt^2/16}$
(Section~\ref{subsec:conditional-means}). Thus for $t>0$, by Jensen's
inequality and the definition of $\nu$,
\[
 \frac{\mathbb E_\nu Y}{N}
 \le\frac1{Nt}\log\frac{\mathbb E_{\mu_L}e^{tY}}{\mu_L(B)}
 \le\frac{\rho(B)}t+\frac t{16}.
\]
The infimum is $\tfrac12\sqrt{\rho(B)}$. Summing over the two
parities gives the stated bounds. Since $\rho(B)\le2e^{-d^{3/4}}$,
we obtain
\[
 \frac1N\sum_x|\nu(x\in I)-pa_x|=o(p),\qquad
 \frac1N\sum_x|a_x-f_s(m_x)|=o(1).
\]

\subsection{Variation within a parity}\label{subsec:strategy-variation}

The approximation of $a_x$ by $f_s(m_x)$ and the excess
\eqref{eq:strategy-excess} force $a_x$ to differ substantially from
$m_x$ on average. Indeed, $a_*$ lies
between $m_x$ and $f_s(m_x)$ since $f_s$ is decreasing and fixes
$a_*$. But $a_x$ could differ from $m_x$ even if $a_x$ took just two
values, one on each parity. Here the signs in the dominoes become
essential.

Suppose $\nu(x\in I)=pa_x$ exactly and $a_x$ is constant on each
parity within each domino. The two blocks give equal weight to each
parity, so their expected signed occupations would agree. The prescribed
signs force this common expectation to vanish, so the two parity
values would coincide. As every edge of $T_L$ lies in a domino of
$\mathcal D$, this would give $a_x=m_x$ everywhere.

To make this quantitative, for each domino $D$ let $w_D(x)$ be the
sum of the weights of $x$ in its two blocks. Each block gives weight
$3^d/2$ to each parity
(Lemma~\ref{lem:weighted-cover}). Write
\[
 \bar a_D^P=3^{-d}\sum_{x\in P}w_D(x)a_x,\qquad
 \mathcal V=\frac1N\sum_{D\in\mathcal D}\sum_x
      w_D(x)|a_x-\bar a_D^{P_x}|.
\]
Thus $\mathcal V$ measures variation about a separate mean for each
parity in each domino. We show in Section~\ref{subsec:signs-to-means} that
\[
 \delta_\varepsilon\le\bar a-a_*
 \le\frac1N\sum_x|a_x-m_x|+o(1)
 \le12\mathcal V+o(1).
\]

To see the last inequality, replace $\nu(x\in I)$ in each domino by
$p\bar a_D^{P_x}$. This predicts the same expected signed occupation
$p3^d(\bar a_D^E-\bar a_D^O)/2$ in both blocks. Since $B\subseteq F$,
one actual expectation is nonpositive and the other nonnegative.
Thus in at least one block the absolute error is at least the
magnitude of the prediction. The sum of absolute errors is at most
$pN\mathcal V+o(pN)$ since the weights of each site sum to one.

Thus for a uniformly chosen domino $D$, since $|\mathcal D|=N/(2\cdot3^d)$,
\[
 \mathbb E_D|\bar a_D^E-\bar a_D^O|\le4\mathcal V+o(1).
\]
Moving both parity means to their midpoint therefore increases the
mean absolute deviation by at most half this bound, giving at most
$3\mathcal V+o(1)$. Now every edge $xy$ has common weight
$\sum_D\min\{w_D(x),w_D(y)\}\ge1/2$. Comparing $a_x$ and $a_y$
with the same midpoint in each common domino and averaging over
edges gives the required bound on the mean of $|a_x-m_x|$. Thus
$\mathcal V$ is bounded away from zero.

\subsection{Detecting variation in a single configuration}
\label{subsec:strategy-observations}

We have found substantial differences between availability probabilities
under $\nu$. The symmetry and positive interaction of $\mu_L$ need
not survive conditioning on $B$. We therefore seek an event
$\mathcal E$ describing a pattern of local observations which is likely
under $\nu$ but extremely unlikely under $\mu_L$.

Our choice of $B$ has already provided us with a way to estimate
$a_x$ from a single configuration.
Indeed, $U_x=f_s(S_x/(2d))=(1+\lambda)^{-S_x}$ and $a_x$ are both
close to $f_s(m_x)$ on average by Section~\ref{subsec:strategy-conditioning},
so $N^{-1}\sum_x\mathbb E_\nu|U_x-a_x|=o(1)$.

\paragraph{Leaving room for paths.}
The switching argument requires interaction between two sites even
after we specify all other observed occupations. Observing the entire
even parity would destroy this interaction beyond distance two.
Indeed, consider two even sites at distance greater than two.
Under $\mu_L$ their occupations are independent given the occupations
of all other even sites. Deleting the specified even sites and the
neighbours of those occupied leaves the two sites at the centres of
disjoint stars.

We shall leave entire layers unobserved, allowing us to connect
sites in an observed layer by a short path through the intervening
layers. We therefore compute $S_x$ in the layer $\{y:y_i=x_i\}$
for a suitable direction $i$, omitting that direction both when
listing the neighbours of $x$ and when checking their availability.
Write $S_x^{(i)}$ for this count and
$U_x^{(i)}=(1+\lambda)^{-S_x^{(i)}}$. This uses only occupations on
$P_x$ within two steps of $x$ in the layer. It is nondecreasing in
these occupations since adding occupied sites can only decrease the count.

Omitting a direction loses two neighbours. Each remaining neighbour
can change its availability only if one of its two neighbours in the
omitted direction is occupied. Using the occupation estimates,
Section~\ref{sec:conditioning} gives
\[
 \frac1N\sum_x\max_i\mathbb E_\nu|U_x^{(i)}-a_x|=o(1).
\]
For a small fixed margin $\eta>0$ discard sites where the maximum
expected error exceeds $\eta/100$. This removes only $o(N)$ sites.
It is important to do this \emph{before} selecting pairs, since they
may cover only a vanishing fraction of the sites and we shall choose
the omitted direction only after finding the pairs.

\paragraph{A common threshold.}
We shall compare the event $\mathcal E$ with its reflection under
the original torus law, which gives the two events equal probability.
The reflection may permute the pairs as it exchanges their endpoints.
We therefore seek a single threshold separating the two observations
on many pairs.

Choose a domino $D$ uniformly and, given $D$, choose $x,y$
independently with law $\pi_D(x)=w_D(x)/(2\cdot3^d)$. Each site
drawn this way is uniform on the torus since $\sum_Dw_D(x)=1$.
Averaging first over $y$ on the parity of $x$ gives
$\mathbb E[\mathbf1_{\{P_x=P_y\}}|a_x-a_y|]\ge\mathcal V/2$.
By symmetry the positive part of the difference gives at least
$\mathcal V/4$.

For given $x,y$ the thresholds $t\in[0,1]$ with $a_x>t+\eta$ and
$a_y<t-\eta$ form an interval of length $\max\{a_x-a_y-2\eta,0\}$.
Thus averaging over $t$ loses at most $2\eta$ for the margin and
$o(1)$ for the discarded sites. We can fix a parity $P$ and a
threshold $t$ so that $\mathbb P(x\in H,y\in J)$ is bounded away
from zero, where $H,J$ are the retained sites of $P$ with
$a_x>t+\eta$ and $a_x<t-\eta$, respectively
(Section~\ref{subsec:common-threshold}).

\paragraph{Finding nearby pairs.}
Sites drawn in one domino can be at distance of order $d$, whereas
our lower bound on the probability of a connecting path loses a
factor polynomial in $d$ per step. The useful quantity is the graph
distance from $x$ to the \emph{set} $J$. Given $D$, the difference
$\operatorname{dist}_{T_L}(x,J)-\operatorname{dist}_{T_L}(y,J)$
has mean zero and is concentrated on the scale $\sqrt d$ by bounded
differences. Indeed, $\pi_D$ is a product measure since the two block
weights differ only in the direction of the domino, and changing one
coordinate moves a site at most six steps. When $y\in J$ the second
distance is zero. Choose $K$ so that the probability of a difference
greater than $K\sqrt d$ is less than half of $\mathbb P(x\in H,y\in J)$.
Thus a positive fraction of all sites $x$ belong to $H$ and have
\emph{some} site of $J$ within $K\sqrt d$.

There are at most $(2d+1)^{O(\sqrt d)}$ possible displacements to
such sites, so we can fix $h$ leaving $Ne^{-O(\sqrt d\log d)}$ pairs
$(x,x+h)$ in $H\times J$. Choose $i$ with $h_i=0$, possible since
$h$ has only $O(\sqrt d)$ nonzero coordinates. Keep a most frequent
residue $x_i\equiv z\pmod{12}$, leaving the intervening layers free.

We want a reflection exchanging the sets of endpoints. If $W_0$ is
the set of first endpoints retained so far, counting ordered pairs
by their sum gives $\sum_{r\in T_L}|W_0\cap(r-W_0)|=|W_0|^2$. Thus
for some $r$ the set $W=W_0\cap(r-W_0)$ has size at least
$|W_0|^2/N=Ne^{-O(\sqrt d\log d)}$. Since $r-W=W$, the reflection
$R(x)=r+h-x$ sends $W$ to $W+h$ (Section~\ref{sec:nearby-pairs}).

\paragraph{The event $\mathcal E$.}
All these choices are fixed before we draw a configuration. Let
\[
 \mathcal E=\left\{I\in\Ind(T_L):
 \#\{x\in W:U_x^{(i)}(I)>t>U_{x+h}^{(i)}(I)\}
 \ge\tfrac9{10}|W|\right\}.
\]
For each pair, failure of either inequality requires an error of at
least $\eta$ at one endpoint. The expected error is at most
$\eta/100$ at each endpoint, so the expected fraction of failures under
$\nu$ is at most $1/50$. Markov's inequality gives $\nu(\mathcal E)\ge4/5$.

\subsection{Comparing opposite observations}\label{subsec:strategy-comparison}

We return to $\mu_L$, under which $\mathcal E$ and $R\mathcal E$
are equally likely. The reflection takes $(x,x+h)$ to $(y+h,y)$
with $y=r-x$ ranging over $W$, and $U_{R(x)}^{(i)}(RI)=U_x^{(i)}(I)$.
Since $t$ is common to all pairs, $R\mathcal E$ requires
$U_x^{(i)}<t<U_{x+h}^{(i)}$ on at least nine tenths of the same pairs.

Both events can be viewed as families of subsets of
$\Omega=\{u\in P:u_i\equiv z\pmod{12}\}$. The marginal
$\mathcal M_\Omega(\omega)=\mu_L(I\cap\Omega=\omega)$ sums over
occupations outside $\Omega$, leaving the intervening layers unobserved.
Every subset of $\Omega$ is independent, so we can take unions as well
as intersections.

Fix $\omega\in\mathcal E$ and $\omega'\in R\mathcal E$. For at least
$4|W|/5$ pairs $(x,x+h)$ the observations satisfy opposite inequalities
in $\omega,\omega'$. In passing from $\omega$ to $\omega'$, the
observation at $x$ decreases and that at $x+h$ increases. By
monotonicity and locality there must be a site
$u\in\omega\setminus\omega'$ within two steps of $x$ and a site
$v\in\omega'\setminus\omega$ within two steps of $x+h$, both in the
layer of $x$. Each $u$ can arise from only $O(d^2)$ choices of $x$.
This gives $Ne^{-O(\sqrt d\log d)}$ distinct pairs $(u,v)$ with
$u_i=v_i$ and $\operatorname{dist}_{T_L}(u,v)=O(\sqrt d)$.

For each such pair the two occupations occur in different
configurations. Taking intersection and union puts them
together in one configuration and leaves both sites vacant in the
other. Positive interaction favours this change. We shall show that
the combined effect of many such pairs gives
\[
 \mathcal M_\Omega(\omega)\mathcal M_\Omega(\omega')
 \le e^{-2Ne^{-d^{2/3}}}
     \mathcal M_\Omega(\omega\cap\omega')
     \mathcal M_\Omega(\omega\cup\omega').
\]

To express the logarithmic gain as a sum over pairs, add the sites of
$\omega\setminus\omega'$ in the same order to
$\omega\cap\omega'$ and to $\omega'$, obtaining $\omega$ and
$\omega\cup\omega'$ respectively. The increment in $\log\mathcal M_\Omega$
on adding $u$ is the conditional log odds of occupying $u$. To compare
the two increments, occupy the sites $v\in\omega'\setminus\omega$
one at a time. Thus the logarithmic gain is a sum of changes in log
odds, one for each pair $u,v$ changing occupation in opposite directions.

For one summand fix the occupations on $\Omega\setminus\{u,v\}$
as in that comparison. This prescription varies from summand to
summand. Write $p_{ab}$ for the conditional probability under $\mu_L$
that the occupation indicators of $u,v$ are $a,b$, respectively,
given the prescription.

Take two independent configurations $I,I'$ under $\mu_L$ with the
given prescription. Suppose $I$ contains both $u,v$ and $I'$ contains
neither. If $u,v$ are disconnected in $I\triangle I'$, interchange
the occupations in $I,I'$ on the component of $v$. This puts $u,v$
in different configurations and preserves the joint weight. The
prescription is unchanged since the samples agree at all other sites
of $\Omega$. Conversely, if $u$ is only in $I$ and $v$ only in $I'$,
they must be disconnected since they have the same parity and
occupations alternate along paths in $I\triangle I'$.

Now condition on $I$ containing both $u,v$ and $I'$ containing
neither. The bijection gives the probability of disconnection in
$I\triangle I'$ as $p_{10}p_{01}/(p_{11}p_{00})$. Thus, writing
$u\leftrightarrow v$ for connection in this graph, the change in
log odds satisfies (Lemma~\ref{lem:conditional-interaction})
\[
 \log\frac{p_{11}p_{00}}{p_{10}p_{01}}
 =-\log\mathbb P(u\nleftrightarrow v)
 \ge\mathbb P(u\leftrightarrow v).
\]

Thus every summand is nonnegative. For each of the nearby pairs
$(u,v)$ found above we can give a uniform lower bound on the
connection probability. Take two steps in direction $e_i$ from both ends
and join the resulting sites by a shortest path in the parallel
layer. Require the internal vertices of parity $P$ to be occupied
in $I$ and the others in $I'$. This puts the whole path in
$I\triangle I'$. Since the observed layers are twelve steps apart,
the internal vertices have no neighbours in $\Omega$ other than
$u,v$, which are vacant in $I'$. Thus these requirements are
compatible with every prescription on $\Omega\setminus\{u,v\}$.

In either configuration the required occupations all lie in one
parity. We can first make their neighbours vacant, with probability
at least $1-p$ for each successive vacancy, and then occupy the
required sites independently with probability $p$. Allowing for at
most $2d$ neighbours per site gives a lower bound of $p(1+\lambda)^{-2d}$
per required occupation. This is only polynomially small in $d$,
since $e/2+\varepsilon\le d\lambda\le C\log d$. Thus the connection
probability is at least $e^{-O(\sqrt d\log d)}$. We estimate each
summand under its own conditional law. Thus we need only one path at
a time and the paths may overlap freely.

The total logarithmic gain is at least $Ne^{-O(\sqrt d\log d)}$,
which exceeds $2Ne^{-d^{2/3}}$. This explains the choice of scales
\[
 \sqrt d\log d\ll d^{2/3}\ll d^{3/4}\ll d^{4/5}\ll d.
\]
The gain dominates the loss from conditioning on $B$. Approximating
the neighbourhood counts contributes only $o(Ne^{-d^{3/4}})$ to that
loss, and the factor $3^d$ makes even the rate $e^{-d^{3/4}}$ sufficient
for the Peierls argument.

Many pairs of sets can have the same intersection and union.
The four functions theorem of Ahlswede and Daykin~\cite{AD}
nevertheless allows us to sum the comparison. Since the marginal
probabilities sum to one, we obtain the desired contradiction
\[
 \bigl(\tfrac45\mu_L(B)\bigr)^2\le\mu_L(\mathcal E)^2
 =\mu_L(\mathcal E)\mu_L(R\mathcal E)
 \le e^{-2Ne^{-d^{2/3}}}<\bigl(\tfrac45\mu_L(B)\bigr)^2.
\]

\clearpage
\part{From local parity preferences to coexistence}

\section{Weighted blocks and the reduction to complete repetitions}
\label{sec:physical-defects}

Our goal in Part~I is to deduce coexistence (Theorem~\ref{thm:upper})
from the rarity of complete repetitions (Theorem~\ref{thm:repetition}).
If the blocks at the origin and at a distant site on a torus agree
with high probability, conditioning on the parity favoured in the
distant block gives two different limiting laws at the origin.
A planar Peierls argument reduces distant agreement to estimates
for prescribed failures of agreement between neighbours. Reflections
reduce these estimates to the case where agreement fails on every
edge of a fixed matching. We give the deduction in
Section~\ref{subsec:reduction}, deferring the three steps to
Sections~\ref{sec:outer-DLR}--\ref{sec:outer-chessboard} and the
estimate for the whole matching to Part~\ref{part:rarity}.

\subsection{The torus and the weighted block cover}\label{subsec:blocks}

We use closed blocks so that reflection in their common face
interchanges two neighbouring blocks and fixes all the sites they
share. We divide the weight of each site equally among the blocks
containing it so that the block counts sum to the total occupation.

Fix an integer $L\in12\mathbb N$ and work on the nearest-neighbour torus
\[
 T_L=(\mathbb Z/L\mathbb Z)^d,\qquad N=L^d,\qquad \mu_L=\mu_{T_L,\lambda}.
\]
Because $L$ is even, $T_L$ is bipartite with even and odd vertex sets
$E$ and $O$. Write $\sigma_x=+1$ for $x\in E$,
$\sigma_x=-1$ for $x\in O$, and
$X_x(I)=\mathbf1_{\{x\in I\}}$.

We index the $N/3^d$ blocks by $\mathcal B_L=(\mathbb Z/(L/3)\mathbb Z)^d$.
Each $b\in\mathcal B_L$ labels the closed cube
$3b+\{0,1,2,3\}^d\subset T_L$ (coordinates modulo $L$).
In each coordinate a boundary site splits its weight
between two intervals. Thus the weight of $x$ in block $b$ is
\[
 w_b(x)=\prod_{j=1}^d w(x_j-3b_j),\qquad
 \bigl(w(0),w(1),w(2),w(3)\bigr)=\bigl(\tfrac12,1,1,\tfrac12\bigr),
\]
where $w$ vanishes elsewhere on $\mathbb Z/L\mathbb Z$.

The two parities have equal weight in each block, so neither has an
advantage in the comparison of occupation counts. We shall also need
an overlap estimate in Section~\ref{subsec:signs-to-means}. Even for
an edge with an endpoint on a face, the blocks containing both ends
carry enough weight to bound variation along the edge in terms of
variation within blocks.

\begin{lemma}[Weighted block cover]\label{lem:weighted-cover}
For every $x\in T_L$ and $b\in\mathcal B_L$,
\[
 \sum_{c\in\mathcal B_L}w_c(x)=1,\qquad
 \sum_{y\in E}w_b(y)=\sum_{y\in O}w_b(y)=\frac{3^d}{2}.
\]
For every edge $xy$ of $T_L$,
\[
 \sum_{b\in\mathcal B_L}\min\{w_b(x),w_b(y)\}\ge\tfrac12.
\]
\end{lemma}

\begin{proof}
In one coordinate the two half-weights at a common boundary add to
one, and at an interior site the unique weight is one. Taking products
gives the cover identity. In each interval the weights have total sum
$\tfrac12+1+1+\tfrac12=3$ and alternating sum
$\tfrac12-1+1-\tfrac12=0$. Hence $\sum_y w_b(y)=3^d$ and
$\sum_y\sigma_yw_b(y)=0$, giving the two parity sums.

Suppose $y=x+e_i$, where $e_i$ is the $i$th unit vector, and write
$x_i=3k+t$ with $t\in\{0,1,2\}$. Only blocks with $b_i=k$ can contain
both vertices, including when $x_i=L-1$ and $y_i=0$. Taking the common
factors outside the minimum gives
\[
 \sum_b\min\{w_b(x),w_b(y)\}
 =\min\{w(t),w(t+1)\}
    \sum_{b:\,b_i=k}\prod_{j\ne i}w(x_j-3b_j)
 \ge\tfrac12,
\]
since the sum on the right is one by the cover identity in the
remaining coordinates.
\end{proof}

\subsection{Parity signs and bad edges}\label{subsec:signs}

A block can favour one parity even when both parities have many
occupied sites. We use the difference of their weighted occupations
and its sign,
\[
 M_b(I)=\sum_{x\in T_L}\sigma_xw_b(x)X_x(I),
 \qquad g_b(I)=\operatorname{sgn}M_b(I).
\]
We say that $b$ favours the even parity if $g_b=+1$ and the odd parity
if $g_b=-1$. A tie gives $g_b=0$. The sign $g_0$ is our local
observable on the fixed window $\{0,1,2,3\}^d$.

Two blocks agree if they favour the same parity, i.e. if
$g_b=g_c\ne0$. Give $\mathcal B_L$ its nearest-neighbour edges.
Call an edge $bc$ \emph{good} if its blocks agree and \emph{bad}
otherwise, i.e. if $M_bM_c\le0$. Thus if two distinct blocks fail
to agree, every path joining them contains a bad edge.

To estimate the probability of prescribed bad edges we shall reflect the
two blocks of each edge together. We call the pair $D=\{b,c\}$ a
\emph{domino} and write $w_D=w_b+w_c$. For any partition $\mathcal D$
of $\mathcal B_L$ into dominoes, Lemma~\ref{lem:weighted-cover} gives
\begin{equation}\label{eq:domino-cover}
 \sum_{D\in\mathcal D}w_D(x)=1,\qquad
 \sum_{y\in E}w_D(y)=\sum_{y\in O}w_D(y)=3^d
 \quad(D\in\mathcal D).
\end{equation}
For every edge $xy$ of $T_L$, we also have
\begin{equation}\label{eq:domino-overlap}
 \sum_{D\in\mathcal D}\min\{w_D(x),w_D(y)\}
 \ge\sum_{b\in\mathcal B_L}\min\{w_b(x),w_b(y)\}
 \ge\tfrac12,
\end{equation}
since for each domino the sum of the two minima is at most both
$w_D(x)$ and $w_D(y)$.

\subsection{From distant agreement to complete repetitions}
\label{subsec:reduction}

We first specify the agreement of two blocks that suffices for
coexistence. We choose the distant block so that the two blocks are
opposite corners of a square in the block lattice. This will let us
count the possible obstructions to agreement in just two dimensions.
Assume $d\ge2$, write $L=12m$ and take
$s_L=(m,m,0,\ldots,0)\in\mathcal B_L$.
The block indexed by $s_L$ is the translate of the origin block by
$(L/4,L/4,0,\ldots,0)$. For any fixed finite $\Lambda\subset\mathbb Z^d$,
viewed modulo $L$, the sign $g_{s_L}$ is determined by the occupations
outside $\Lambda$ for all large $L$. Conditioning on this sign therefore
leaves the conditional law in $\Lambda$ given its exterior unchanged.
In Section~\ref{sec:outer-DLR} we use this fact to obtain two Gibbs
measures distinguished by $g_0$, defined on $\mathbb Z^d$ by the same
weights on $\{0,1,2,3\}^d$.

\begin{lemma}[Coexistence from distant agreement]\label{lem:coexistence-from-agreement}
Fix $d\ge2$ and $\lambda>0$. Suppose that for every $L\in12\mathbb N$,
\[
 \mu_L(g_0=g_{s_L}\ne0)\ge\frac{99}{100}.
\]
Then there are Gibbs measures $\gamma^+$ and $\gamma^-$ on
$\mathbb Z^d$ at activity $\lambda$ such that
\[
 \gamma^+(g_0=+1)>\tfrac12>\gamma^-(g_0=+1).
\]
\end{lemma}

To obtain agreement it suffices to find a path of good edges from $0$
to $s_L$. We look for such a path in the square
\[
 \{(u,v,0,\ldots,0):u,v\in\{0,\ldots,m\}\}\subseteq\mathcal B_L
\]
with its nearest-neighbour edges. If the corner blocks fail to agree,
the bad edges meet every path between them. We show
in Section~\ref{sec:outer-agreement} that a chain of distinct bad edges
then joins the two boundary paths from $0$ to $s_L$, with consecutive
edges of the chain lying on a common unit square.

For any set $S$ of edges of $\mathcal B_L$, write
\[
 \mathcal C_S=\bigcap_{\{b,c\}\in S}\{M_bM_c\le0\}
\]
for the event that every edge of $S$ is bad. Counting the possible
chains gives the following bound.

\begin{lemma}[Planar Peierls bound]\label{lem:peierls-bound}
There is an absolute constant $\rho\in(0,1)$ such that, if
$\mu_L(\mathcal C_S)\le\rho^{|S|}$ for every set $S$ of edges of the
square, then $\mu_L(g_0=g_{s_L}\ne0)\ge99/100$.
\end{lemma}

The edges in $S$ need not be disjoint. We can afford to keep only a
fixed fraction of them if we can arrange that the corresponding
dominoes belong to a regular array to which we can apply reflections.
Each edge of $\mathcal B_L$ has a unique representation $\{b,b+e_j\}$.
We group edges according to $j$ and the parity of $b_j$.
For $1\le j\le d$ and $r\in\{0,1\}$ let
\[
 \mathcal D_{j,r}
 =\bigl\{\{b,b+e_j\}:b\in\mathcal B_L,\ b_j\equiv r\pmod 2\bigr\}.
\]
Since $L/3=4m$ is even, each $\mathcal D_{j,r}$ is a perfect matching
of $N/(2\cdot3^d)$ dominoes. Together these $2d$ matchings partition
the edges of $\mathcal B_L$.

For $\mathcal D=\mathcal D_{j,r}$ the dominoes form an array of
closed boxes of side length~$6$ in direction $j$ and~$3$ in all
other directions. Reflection in a common face takes one domino to
its neighbour. It preserves vertex parity since the face lies in an
integer coordinate plane, and carries the block weights to the reflected
weights since $w(t)=w(3-t)$. Thus it carries the bad-edge event of one
domino to that of the other.

We call $\mathcal C_{\mathcal D}$ the \emph{complete repetition}
of a bad edge on $\mathcal D$. In Section~\ref{sec:outer-chessboard}
we use the reflections to compare prescribed bad edges with their
complete repetition.

\begin{lemma}[Chessboard inequality]\label{lem:chessboard}
For every $\mathcal D=\mathcal D_{j,r}$ and every $S\subseteq\mathcal D$,
\[
 \mu_L(\mathcal C_S)
 \le\mu_L(\mathcal C_{\mathcal D})^{|S|/|\mathcal D|}.
\]
\end{lemma}

Since $N/|\mathcal D|=2\cdot3^d$, a bound $\mu_L(\mathcal C_{\mathcal D})
\le e^{-aN}$ gives a factor $e^{-2a3^d}$ per prescribed edge in
$\mathcal D$. Thus even $a=e^{-d^{3/4}}$ will suffice. In Part~II we
prove the following estimate.

\begin{theorem}[Rarity of complete repetitions]\label{thm:repetition}
For every fixed $\varepsilon,C>0$ and all sufficiently large $d$,
if
\[
 e/2+\varepsilon\le d\lambda\le C\log d,
\]
then for every $L\in12\mathbb N$ and every $\mathcal D=\mathcal D_{j,r}$,
\[
 \mu_L(\mathcal C_{\mathcal D})\le\exp\bigl(-Ne^{-d^{3/4}}\bigr).
\]
\end{theorem}

\begin{proof}[Deduction of Theorem~\ref{thm:upper} from Lemmas~\ref{lem:coexistence-from-agreement}--\ref{lem:chessboard} and Theorem~\ref{thm:repetition}]
Fix $\varepsilon>0$ and take $C$ larger than the absolute constant
in Hadas and Peled~\cite[Theorem~1.1]{HP}. Their theorem gives
coexistence for $d\ge2$ and $d\lambda>C\log d$. It therefore suffices
to consider the interval in Theorem~\ref{thm:repetition}.

Let $S$ be any set of edges of the square. Only the first two
coordinate directions occur, so the four matchings $\mathcal D_{j,r}$
with $j\in\{1,2\}$ and $r\in\{0,1\}$ cover $S$. Choose one of them,
$\mathcal D$, with $|S\cap\mathcal D|\ge |S|/4$.
By Lemma~\ref{lem:chessboard} and Theorem~\ref{thm:repetition},
for all sufficiently large $d$ we have
\begin{align*}
 \mu_L(\mathcal C_S)
 &\le \mu_L(\mathcal C_{S\cap\mathcal D})
 \le \mu_L(\mathcal C_{\mathcal D})^{|S\cap\mathcal D|/|\mathcal D|}\\
 &\le \exp\left(-Ne^{-d^{3/4}}\frac{|S|}{4}\frac{2\cdot3^d}{N}\right)
 =\exp\left(-\tfrac12\,3^d e^{-d^{3/4}}|S|\right).
\end{align*}
Since $3^d e^{-d^{3/4}}=\exp(d\log3-d^{3/4})\to\infty$, the last
expression is at most $\rho^{|S|}$ for the constant $\rho$ in
Lemma~\ref{lem:peierls-bound} once $d$ is sufficiently large in terms
of $\varepsilon$ and $C$ alone. The lemma gives
$\mu_L(g_0=g_{s_L}\ne0)\ge99/100$ for every $L\in12\mathbb N$,
so Lemma~\ref{lem:coexistence-from-agreement} gives coexistence.
\end{proof}

\section{Distant agreement and Gibbs measures}\label{sec:outer-DLR}

Here we prove Lemma~\ref{lem:coexistence-from-agreement}, which
turns agreement on finite tori into coexistence on $\mathbb Z^d$.
The two blocks play different roles. The sign at the distant block
selects a law without affecting the Gibbs specification in any
fixed window once $L$ is large. The sign at the origin distinguishes
the two laws by an amount that persists in the limit.

\begin{proof}[Proof of Lemma~\ref{lem:coexistence-from-agreement}]
We condition on each of the two nonzero values of $g_{s_L}$ in turn.
To see that these values are equally likely, reflect the torus through
the middle of the block at $s_L$ by the map
\[
 R(x_1,x_2,\ldots,x_d)=(L/2+3-x_1,x_2,\ldots,x_d)\pmod L.
\]
This automorphism preserves $\mu_L$ and reverses vertex parity, since
$L/2+3$ is odd. It sends the first coordinate $L/4+t$ to $L/4+3-t$,
so $w_{s_L}(Rx)=w_{s_L}(x)$ by the symmetry of the weights. Thus
$M_{s_L}(RI)=-M_{s_L}(I)$.

For each $a\in\{+1,-1\}$ the agreement hypothesis now gives
\[
 \mu_L(g_{s_L}=a)=\tfrac12\mu_L(g_{s_L}\ne0)\ge\frac{99}{200}.
\]
Thus for $\widehat\mu_L^a=\mu_L(\,\cdot\mid g_{s_L}=a)$ we have
\[
 \widehat\mu_L^a(g_0\ne a)
 =\frac{\mu_L(g_0\ne a,\,g_{s_L}=a)}{\mu_L(g_{s_L}=a)}
 \le\frac{1-\mu_L(g_0=g_{s_L}\ne0)}{\mu_L(g_{s_L}=a)}
 \le\frac{1/100}{99/200}=\frac{2}{99}.
\]

Identify $T_L$ with the centred box $[-L/2,L/2)^d\cap\mathbb Z^d$
and extend each configuration by vacant sites outside the box.
The extended configurations belong to $\Ind(\mathbb Z^d)$ since
every lattice edge within the box is also a torus edge.
As a closed subspace of $\{0,1\}^{\mathbb Z^d}$ with the product
topology, $\Ind(\mathbb Z^d)$ is compact and metrisable. By weak
compactness of probability measures on this space, we may take a common
subsequence along which $L\to\infty$ and the laws
$\widehat\mu_L^+$ and $\widehat\mu_L^-$ converge weakly to probability
measures $\gamma^+$ and $\gamma^-$ on $\Ind(\mathbb Z^d)$.
Since $g_0$ depends only on the sites in $\{0,1,2,3\}^d$, the bound
$\gamma^a(g_0\ne a)\le2/99$ follows by weak convergence. In particular,
\[
 \gamma^+(g_0=+1)\ge 1-\frac{2}{99}>\frac12>
 \frac{2}{99}\ge\gamma^-(g_0=+1).
\]

It remains to verify the DLR specification~\eqref{eq:DLR} for each
$\gamma^a$. To pass to the limit we will integrate the conditional
probability against indicators of exterior events depending on
finitely many sites. Fix a finite $\Lambda\subset\mathbb Z^d$, a set
$J\subseteq\Lambda$ and a cylinder event $\mathcal A$ depending on
finitely many sites outside $\Lambda$. Write $\partial\Lambda$ for
the sites outside $\Lambda$ with a neighbour in $\Lambda$.
For all sufficiently large $L$, the sets $\Lambda$, $\partial\Lambda$
and the sites determining $\mathcal A$ lie in the interior of the
centred box, and the window $(L/4,L/4,0,\ldots,0)+\{0,1,2,3\}^d$
determining $g_{s_L}$ is disjoint from $\Lambda$.

Fix $\xi$ with $\widehat\mu_L^a(I\setminus\Lambda=\xi)>0$.
Changing the occupations in $\Lambda$ cannot change $g_{s_L}$, and
no edge incident with $\Lambda$ wraps around the torus. Thus the
possible occupations inside $\Lambda$ are precisely the sets
$J'\in\mathcal I_\Lambda(\xi)$. Their weights
$\lambda^{|\xi|+|J'|}$ are proportional to $\lambda^{|J'|}$.
Averaging over the exterior gives
\[
 \widehat\mu_L^a(\mathcal A\cap\{I\cap\Lambda=J\})
 =\mathbb E_{\widehat\mu_L^a}\!\left[
 \mathbf1_{\mathcal A}\,
 \frac{\lambda^{|J|}\,\mathbf1_{\{J\in\mathcal I_\Lambda(I\setminus\Lambda)\}}}
 {\sum_{J'\in\mathcal I_\Lambda(I\setminus\Lambda)}\lambda^{|J'|}}
 \right].
\]
The fraction depends only on $I\cap\partial\Lambda$, since these
occupied sites determine which vertices of $\Lambda$ are blocked by
exterior neighbours. Both sides are therefore expectations of fixed
cylinder functions, so the identity passes to the weak limit $\gamma^a$.
By the monotone class theorem it holds for every event $\mathcal A$
in the exterior sigma-field. This is precisely \eqref{eq:DLR} for
$\gamma^a$.
\end{proof}

\section{A planar Peierls argument}\label{sec:outer-agreement}

We prove Lemma~\ref{lem:peierls-bound}, which deduces agreement of
the two corner blocks from exponential bounds on prescribed bad
edges. Failure of agreement forces a chain of bad edges joining the
two boundary paths in Section~\ref{subsec:reduction}. The key to a
bound uniform in the side length is that a short chain can start
only near a corner common to the two paths.

Identify the square with $\{0,\ldots,m\}^2$, where $m=L/12$. Denote
by $P$ and $Q$ the boundary paths from $0$ to $s_L=(m,m)$ via
$(m,0)$ and $(0,m)$ respectively. We regard two distinct edges as
adjacent if they lie on a common unit square. A \emph{chain} is a
sequence of distinct edges in which consecutive edges are adjacent.

\begin{lemma}[Planar separation]\label{lem:planar-separation}
If every path from $0$ to $s_L$ in the square contains a bad edge,
there is a chain of bad edges starting on $P$ and ending on $Q$.
\end{lemma}

\begin{proof}[Proof of Lemma~\ref{lem:peierls-bound}]
If $g_0g_{s_L}\le0$, no path of good edges joins $0$ to $s_L$.
By Lemma~\ref{lem:planar-separation} it suffices to bound the probability
of a chain of bad edges from $P$ to $Q$.

Although $P$ has $2m$ edges, at most $2(k-1)$ of them can start such
a chain of $k$ edges. Indeed, consider the difference $u-v$ at the
midpoint $(u,v)$ of each edge. On $P$ each value $j-\tfrac12$ with
$1\le j\le m$ occurs twice, whereas on $Q$ all values are at most
$-\tfrac12$. On adjacent edges the difference changes by at most one.
Thus a chain starting at $u-v=j-\tfrac12$ on $P$ needs at least $j$
steps to reach $Q$, so $j\le k-1$. Each subsequent edge has at most
six choices, since the preceding edge belongs to at most two unit
squares, each with three other edges.

Take $\rho=1/100$. For each such chain with edge set $S$, we have
$|S|=k$ by distinctness, so $\mu_L(\mathcal C_S)\le\rho^k$ by
hypothesis. Summing over chains gives
\[
 1-\mu_L(g_0=g_{s_L}\ne0)
 \le \sum_{k\ge2}2(k-1)6^{k-1}\rho^k
 =\frac{12\rho^2}{(1-6\rho)^2}<\frac1{100}.\qedhere
\]
\end{proof}

\begin{proof}[Proof of Lemma~\ref{lem:planar-separation}]
Let $A$ consist of the vertices reachable from $0$ by good edges in
the square. Then $0\in A$ and $s_L\notin A$. The cut $\delta A$
consists of the edges with exactly one endpoint in $A$. Each of these
edges is bad, since a good edge would make its other endpoint reachable.

Let $F$ be a component of $\delta A$ under the adjacency defined above.
Going around a unit square we enter $A$ as often as we leave it, so
the square has an even number of edges in $\delta A$. These edges are
mutually adjacent, so either all or none belong to $F$. Thus each unit
square has an even number of edges in $F$. Summing over the unit squares
counts each interior edge of $F$ twice and each boundary edge once, giving
\[
 |F\cap P|\equiv |F\cap Q|\pmod 2.
\]
Since $P$ starts in $A$ and ends outside $A$, $|P\cap\delta A|$ is
odd. Thus some component $F$ has $|F\cap P|$ odd, so $|F\cap Q|$ is
odd as well. A shortest path in this component from an edge of $P$ to
an edge of $Q$ gives the required chain.
\end{proof}

\section{The chessboard inequality}\label{sec:outer-chessboard}

We prove Lemma~\ref{lem:chessboard}, which reduces the estimates
for prescribed bad edges in the Peierls argument to an estimate for
a complete repetition. Fix a matching $\mathcal D=\mathcal D_{j,r}$.
For nonempty $S\subseteq\mathcal D$ we want to show that
$\mu_L(\mathcal C_S)^{1/|S|}$ is largest when $S=\mathcal D$.
Equivalently, we want to show that
\[
 F(S):=\frac{\mu_L(\mathcal C_S)}
             {\mu_L(\mathcal C_{\mathcal D})^{|S|/|\mathcal D|}}
 \le 1\qquad(S\subseteq\mathcal D).
\]
The empty independent set makes every edge bad, so the denominator is
positive. We shall see that if $S$ maximises $F$, copying the
prescriptions from either half of the torus into the other by
reflection gives another maximiser. We can thus enlarge a rectangle
of prescribed dominoes until it fills the array. We adapt the
argument of Biskup~\cite[proof of Theorem~5.8]{Biskup}
to dominoes. Hadas and Peled~\cite[Proposition~12.1]{HP} give the
corresponding estimate for cubes in the hard-core model.

In direction $i$ the array of dominoes has $L/6$ layers if $i=j$
and $L/3$ otherwise. The planes between layers are $x_i=a$ with
\[
 a\equiv 3r\pmod 6\quad\text{if }i=j,\qquad
 a\equiv 0\pmod 3\quad\text{if }i\ne j.
\]
As $12\mid L$, the number of layers is even. Cut along any such plane
and the opposite plane $x_i=a+L/2$. Write $S_+$ and $S_-$ for the
dominoes of $S$ lying in the two closed halves, with $i$th coordinate
in $[a,a+L/2]$ and $[a-L/2,a]$ respectively, taken modulo $L$.
Each domino lies in exactly one half, although sites on the cutting
planes belong to both.

Let $R$ replace $x_i$ by $2a-x_i\pmod L$ and leave the other coordinates
unchanged. This reflection fixes both planes pointwise and exchanges
the two halves. It sends a block $b$ to the block with $i$th coordinate
$2a/3-1-b_i$ modulo $L/3$. In particular, for $i=j$ a domino starting
at $b_j$ now starts at $2a/3-2-b_j$, still of parity $r$. For $i\ne j$
the starting coordinate $b_j$ is unchanged. Thus $R$ permutes
$\mathcal D$ and, as in Section~\ref{subsec:reduction}, it carries the
bad-edge event of each domino to that of its image.

Although the two halves share sites, conditioning on the occupations
on the cutting planes makes the two open halves independent. This
will give the following inequality by Cauchy--Schwarz.

\begin{lemma}[Reflection inequality]\label{lem:half-reflection}
For every $S\subseteq\mathcal D$ and every such cut,
\[
 \mu_L(\mathcal C_S)^2
 \le \mu_L(\mathcal C_{S_+\cup R S_+})\,
     \mu_L(\mathcal C_{S_-\cup R S_-}).
\]
\end{lemma}

\begin{proof}[Proof of Lemma~\ref{lem:chessboard}]
Since $|S_\pm\cup R S_\pm|=2|S_\pm|$ and $|S_+|+|S_-|=|S|$,
Lemma~\ref{lem:half-reflection} gives
\[
 F(S)^2\le F(S_+\cup R S_+)\,F(S_-\cup R S_-).
\]
If $S$ maximises $F$, neither factor on the right can exceed $F(S)$,
so $S_+\cup R S_+$ and $S_-\cup R S_-$ also maximise $F$.

A rectangle in the array $\mathcal D$ is a product of cyclic intervals
of domino positions. Since $F(\varnothing)=F(\mathcal D)=1$, there
is a nonempty maximiser. Choose a rectangle containing as many dominoes
as possible subject to lying in some maximiser $S$.

Suppose the rectangle occupies $k<n$ consecutive layers in direction $i$,
where the array has $n$ layers. Choose the plane $x_i=a$ immediately
after the last of these $k$ layers. Then $S_-$ contains the last
$\min\{k,n/2\}$ layers of the rectangle. Together with their reflections
they give a rectangle in $S_-\cup R S_-$ with
\[
 2\min\{k,n/2\}=\min\{2k,n\}>k
\]
layers in this direction and the same intervals in all other directions.
This contradicts our choice of rectangle. Hence the rectangle fills
$\mathcal D$, so $\max F=F(\mathcal D)=1$.
\end{proof}

\begin{proof}[Proof of Lemma~\ref{lem:half-reflection}]
Events in opposite halves can involve the same occupation variable.
For example, on $T_{12}$ in dimension two, the dominoes of
$\mathcal D_{1,1}$ given by
$[-3,3]\times[0,3]$ and $[3,9]\times[0,3]$ meet along both $x_1=3$
and $x_1=9$ modulo $12$. Thus $X_{(3,1)}$ occurs with weight $1/2$
in both $M_{(0,0)}$ and $M_{(1,0)}$.

Condition on the set $\xi$ of occupied sites on the two cutting planes.
No edge joins the two open halves. Thus any two independent sets
$J_+,J_-$ in the respective open halves compatible with $\xi$ can be
combined, and the resulting weight is
$\lambda^{|\xi|}\lambda^{|J_+|}\lambda^{|J_-|}$. The occupations in
the two open halves are therefore conditionally independent.

Since $R$ fixes $\xi$ pointwise and preserves $\mu_L$, we have
\[
 p_\pm:=\mu_L(\mathcal C_{S_\pm}\mid\xi)
        =\mu_L(\mathcal C_{R S_\pm}\mid\xi).
\]
Each event $\mathcal C_{S_\pm}$ depends only on $\xi$ and the
occupations in its own open half. Conditional independence gives
\[
 \mu_L(\mathcal C_S)=\mathbb E_{\mu_L}[p_+p_-],\qquad
 \mu_L(\mathcal C_{S_\pm\cup R S_\pm})=\mathbb E_{\mu_L}[p_\pm^2].
\]
The reflection inequality follows by Cauchy--Schwarz.
\end{proof}

\clearpage
\part{Rarity of complete repetitions}\label{part:rarity}

\section{Detecting variation in availability}\label{sec:rarity}

In this section we deduce the rarity of complete repetitions
(Theorem~\ref{thm:repetition}) from three lemmas. Suppose a complete
repetition were too likely. Sections~\ref{sec:variation}
and~\ref{sec:conditioning} give a subevent $B$ on which there is
substantial variation in availability probabilities within a parity
in many dominoes. Section~\ref{sec:nearby-pairs} gives many nearby
pairs displaying this variation, with a reflection exchanging their
sets of endpoints. Detecting the differences in a single configuration
gives an event $\mathcal E$ with $\mu_L(\mathcal E\mid B)\ge4/5$.
Comparing $\mathcal E$ with its reflection in
Section~\ref{sec:opposite-observations} gives the contradictory
bound $\mu_L(\mathcal E)<\mu_L(B)/2$.

Throughout Part~II we fix $\varepsilon,C>0$ and take $d$ sufficiently
large in terms of them.
All estimates are uniform in $L\in12\mathbb N$, the matching
$\mathcal D=\mathcal D_{j,r}$ and the activity $\lambda$ in the range
$e/2+\varepsilon\le q\le C\log d$, where $q=d\lambda$.
We shall derive a contradiction from the inequality
\begin{equation}\label{eq:frequent-repetition}
 \mu_L(\mathcal C_{\mathcal D})>\exp\bigl(-Ne^{-d^{3/4}}\bigr).
\end{equation}

Why pass to a subevent? On $\mathcal C_{\mathcal D}$ we can order
the blocks of each domino as $b,c$ with $M_b\le0\le M_c$.
The order can vary with the
configuration. In fact $\mathbb E_{\mu_L}[M_b\mid\mathcal C_{\mathcal D}]=0$
for every $b$. To see this, take any $i\ne j$. The reflection
$x_i\mapsto 6b_i+3-x_i$ preserves $\mu_L$ and the matching, leaves
$w_b$ unchanged and reverses parity. It thus preserves
$\mathcal C_{\mathcal D}$ and takes $M_b$ to $-M_b$.

Further conditioning on neighbourhood counts can break this symmetry.
If we first fix the orders, then for any subevent $B$ of positive
probability the law $\nu=\mu_L(\,\cdot\mid B)$ satisfies
$\mathbb E_\nu M_b\le0\le\mathbb E_\nu M_c$ for each ordered pair.
Section~\ref{sec:variation} uses these inequalities to obtain
Lemma~\ref{lem:variation} below.

\subsection{Availability and local observations}\label{subsec:availability}

To estimate the probability that a site is available from a single
configuration we use the number of its available neighbours. Two
identities for the original law explain both the link with occupation
and the choice of estimate.

Write $N(x)$ for the neighbourhood of $x$ and $P_x\in\{E,O\}$ for its
parity class. A site is \emph{available} if none of its neighbours
is occupied. Define the availability indicator and the number of
available neighbours by
\[
 A_x=\mathbf1_{\{I\cap N(x)=\varnothing\}},\qquad
 S_x=\sum_{y\sim x}A_y.
\]
Under $\mu_L$, given the occupations on one parity, every subset $J$
of the available sites of the other parity has conditional probability
proportional to $\lambda^{|J|}$. Thus these sites are occupied
independently with probability $p=\lambda/(1+\lambda)$. Conditioning
in turn on the parity opposite to $x$ and on its own parity gives
\begin{equation}\label{eq:resampling}
 \mathbb E_{\mu_L}[X_x\mid I\setminus P_x]=pA_x,\qquad
 \mathbb E_{\mu_L}[A_x\mid I\cap P_x]=(1-p)^{S_x}=(1+\lambda)^{-S_x}.
\end{equation}
Indeed, in the second identity all $S_x$ available neighbours must
remain vacant.

For a law $\nu$ on $\Ind(T_L)$ let $a_x=\mathbb E_\nu A_x$.
The identities need not hold under $\nu=\mu_L(\,\cdot\mid B)$.
To use the signs of the $M_b$ we shall compare $\mathbb E_\nu X_x$
with $pa_x$.
The second identity in \eqref{eq:resampling} suggests using
$U_x=(1+\lambda)^{-S_x}$ to estimate $a_x$ from one sample.
For this we need both $\mathbb E_\nu U_x$ close to $a_x$ and
$U_x$ concentrated about its mean. Section~\ref{sec:conditioning}
shows how to choose $B$ so that both hold for most $x$ under
$\nu=\mu_L(\,\cdot\mid B)$.

We shall compare the observations on our pairs of sites with the
observations in a reflected configuration. The comparison will use
paths joining sites near opposite ends of a pair, so we need to leave
room for these paths in layers where no occupations have been observed.
Fix a coordinate $i$. We call the sets
$\{u\in T_L:u_i=a\}$, for $a\in\mathbb Z/L\mathbb Z$, \emph{layers}
and write $y\sim_i x$ if $y=x\pm e_k$ for some $k\ne i$.
Omitting direction $i$ in both steps of the count gives
\begin{equation}\label{eq:local-observation}
 S_x^{(i)}=\sum_{y\sim_i x}\prod_{z\sim_i y}(1-X_z),
 \qquad U_x^{(i)}=(1+\lambda)^{-S_x^{(i)}}.
\end{equation}
Each product includes $1-X_x$ since $x\sim_i y$. Increasing an
occupation can only decrease $S_x^{(i)}$, so $U_x^{(i)}$ is
nondecreasing in the occupations. It uses only sites $z\in P_x$
with $z_i=x_i$ at distance at most two from $x$.
In Section~\ref{sec:opposite-observations} we shall join sites in this
layer by paths whose internal vertices lie in unobserved layers.

By \eqref{eq:domino-cover} each parity has weight $3^d$ in each
domino $D$. We measure the variation of $a_x$ separately on each
parity within each domino by
\begin{equation}\label{eq:variation}
 \bar a_D^P=\frac1{3^d}\sum_{x\in P}w_D(x)a_x
 \quad(P\in\{E,O\}),\qquad
 \mathcal V=\frac1N\sum_{D\in\mathcal D}\sum_x
         w_D(x)\bigl|a_x-\bar a_D^{P_x}\bigr|.
\end{equation}
In particular, if $a_x$ depends only on $P_x$ then $\mathcal V=0$,
however far apart the two values are.

\begin{lemma}[Variation within dominoes]\label{lem:variation}
There is a constant $c_\varepsilon>0$ such that under
\eqref{eq:frequent-repetition} there exists an event
$B\subseteq\mathcal C_{\mathcal D}$ with
\[
 \mu_L(B)\ge\exp\bigl(-2Ne^{-d^{3/4}}\bigr)
\]
for which $\nu=\mu_L(\,\cdot\mid B)$ satisfies
\begin{equation}\label{eq:variation-conclusion}
 \mathcal V\ge c_\varepsilon,\qquad
 \frac1N\sum_x\max_{1\le i\le d}
     \mathbb E_\nu\bigl|U_x^{(i)}-a_x\bigr|\le 5q d^{-1/10}.
\end{equation}
\end{lemma}

We deduce Lemma~\ref{lem:variation} in Section~\ref{sec:variation}
using a conditioning estimate proved in Section~\ref{sec:conditioning}.
Since $q\le C\log d$,
the error bound tends to zero. The maximum over $i$ is inside the
sum over $x$ because we shall choose the direction to omit only
after finding pairs of sites with separated means.

\subsection{A common threshold}\label{subsec:common-threshold}

We now use the variation in Lemma~\ref{lem:variation} to find many
pairs $(x,y)$ of one parity with $a_x$ large and $a_y$ small.
The reflection that we shall use may take one pair to another with
its endpoints reversed. We therefore want a \emph{common} threshold
$t$ with $a_x>t>a_y$ and room on either side for the errors in the
observations. Then the reflection will reverse the inequalities
between the observations and $t$ even if it permutes the pairs.

Assume \eqref{eq:frequent-repetition} and fix $B$ and $\nu$ as in
Lemma~\ref{lem:variation}. The numbers $a_x$ are now fixed. The
probabilities below refer to a random choice of sites. Choose
$D$ uniformly from $\mathcal D$ and, given $D$, choose $x,y$
independently with law $\pi_D(x)=w_D(x)/(2\cdot3^d)$.
By \eqref{eq:domino-cover} and $|\mathcal D|=N/(2\cdot3^d)$, each of
$x,y$ is uniform on $T_L$. Also $\pi_D(E)=\pi_D(O)=1/2$, so
\[
 \mathbb E\bigl[\mathbf1_{\{P_y=P_x\}}(a_x-a_y)\mid D,x\bigr]
 =\tfrac12\bigl(a_x-\bar a_D^{P_x}\bigr).
\]
By symmetry in $x,y$ and the conditional triangle inequality, writing
$u_+=\max\{u,0\}$, we have
\begin{align*}
 \mathbb E\bigl[\mathbf1_{\{P_x=P_y\}}(a_x-a_y)_+\bigr]
 &=\tfrac12\mathbb E\bigl[\mathbf1_{\{P_x=P_y\}}|a_x-a_y|\bigr]\\
 &\ge\tfrac14\mathbb E\bigl|a_x-\bar a_D^{P_x}\bigr|
 =\tfrac14\mathcal V\ge\tfrac14 c_\varepsilon.
\end{align*}

The pairs we eventually select may cover only a vanishing fraction of
the sites. We therefore discard sites with large expected error
\emph{before} selecting pairs. For the margin $\eta$ on either side of
the threshold and the set of retained sites, put
\[
 \eta=\frac{c_\varepsilon}{32},\qquad
 \mathcal G=\left\{x:\max_{1\le i\le d}\mathbb E_\nu
          |U_x^{(i)}-a_x|\le\frac{\eta}{100}\right\}.
\]
By \eqref{eq:variation-conclusion}, for all sufficiently large $d$,
\[
 \mathbb P(x\notin \mathcal G)=\mathbb P(y\notin \mathcal G)
 =\frac{|T_L\setminus \mathcal G|}{N}\le\frac{500q d^{-1/10}}{\eta}\le\eta.
\]
For fixed $x,y$ the set of $t\in[0,1]$ with $a_x>t+\eta$ and
$a_y<t-\eta$ has length $(a_x-a_y-2\eta)_+$. Thus
\begin{align*}
 &\int_0^1\mathbb P\bigl(P_x=P_y,\ x,y\in \mathcal G,\ a_x>t+\eta,\ a_y<t-\eta\bigr)\,dt\\
 &\qquad=\mathbb E\bigl[\mathbf1_{\{P_x=P_y,\ x,y\in \mathcal G\}}
                             (a_x-a_y-2\eta)_+\bigr]
 \ge \frac{c_\varepsilon}{4}-4\eta=\frac{c_\varepsilon}{8}.
\end{align*}
Here requiring $x,y\in \mathcal G$ loses at most $2\eta$ since $|a_x-a_y|\le1$,
and allowing the margin on each side loses at most another $2\eta$.

Splitting the integral according to the two parities, we can fix
$t\in(0,1)$ and $P\in\{E,O\}$ such that the sets
\[
 H=\{x\in P\cap \mathcal G:a_x>t+\eta\},\qquad
 J=\{y\in P\cap \mathcal G:a_y<t-\eta\}
\]
satisfy
\begin{equation}\label{eq:common-threshold}
 \mathbb E_D\bigl[\pi_D(H)\pi_D(J)\bigr]
 =\mathbb P(x\in H,\ y\in J)\ge\frac{c_\varepsilon}{16}.
\end{equation}

\subsection{Nearby pairs and their observations}\label{subsec:nearby-observations}

We now construct the event $\mathcal E$ that will distinguish
$\nu$ from $\mu_L$. We want to observe many pairs in $H\times J$
and compare the observations with their reflections.
Two sites in one domino can be at distance of order $d$, whereas
the comparison in Section~\ref{sec:opposite-observations} loses a
factor polynomial in $d$ for each step of the connecting path.
We shall find pairs at distance $O(\sqrt d)$.

In Section~\ref{sec:nearby-pairs} we use concentration for the product
measure $\pi_D$ to show that many $x\in H$ are close to the set $J$.
The product structure follows because the weights of the two blocks
in $w_D$ differ only in coordinate $j$.
We keep pairs with a common displacement $h$ of length $O(\sqrt d)$,
so there is a coordinate $i$ with $h_i=0$. This puts the two sites
of each pair in the same layer. We shall also arrange that a single
point reflection $R(x)=R(0)-x$ of $T_L$ exchanges the two sets of
endpoints. We write $\operatorname{dist}_{T_L}$ for graph distance.

\begin{lemma}[Nearby pairs with a common displacement]\label{lem:nearby-pairs}
For every $\alpha>0$ there is a constant $K=K(\alpha)>0$ such that
the following holds for all sufficiently large $d$. Let $H,J$ be
disjoint subsets of one parity $P$ with
$\mathbb E_D[\pi_D(H)\pi_D(J)]\ge\alpha$.
There exist $W\subseteq H$ and $h\in T_L$ with $W+h\subseteq J$,
a coordinate $i$, a residue $z$ modulo $12$ and a reflection $R$
such that
\begin{equation}\label{eq:pair-geometry}
 \begin{gathered}
 |W|\ge N e^{-K\sqrt d\log d},\qquad
 \operatorname{dist}_{T_L}(0,h)\le K\sqrt d,\qquad R(W)=W+h,\\
 h_i=0,\qquad x_i\equiv z\pmod{12}\quad(x\in W).
 \end{gathered}
\end{equation}
\end{lemma}

For the sets $H,J$ in \eqref{eq:common-threshold} we observe both
endpoints of each such pair $(x,x+h)$ with direction $i$ omitted.
If both observations are within $\eta$ of the respective
availability probabilities $a_x,a_{x+h}$, then
$U_x^{(i)}>t>U_{x+h}^{(i)}$ by the definitions
of $H,J$. We allow a tenth of the pairs to fail these inequalities
and consider the event
\begin{equation}\label{eq:opposite-observations}
 \mathcal E=\left\{I\in\Ind(T_L):
 \#\bigl\{x\in W:U_x^{(i)}(I)>t>U_{x+h}^{(i)}(I)\bigr\}
                  \ge \tfrac9{10}|W|\right\}.
\end{equation}
Write $R\mathcal E=\{RI:I\in\mathcal E\}$. Since $R^2$ is the identity,
$R(W+h)=W$. As $x$ runs over $W$, so does $y=R(x+h)=R(x)-h$,
and $R$ takes $(x,x+h)$ to $(y+h,y)$. Also
$U_{R(x)}^{(i)}(RI)=U_x^{(i)}(I)$ by \eqref{eq:local-observation}.
Thus $R\mathcal E$ requires the reverse inequalities
$U_x^{(i)}(I)<t<U_{x+h}^{(i)}(I)$ for at least $9|W|/10$ sites
$x\in W$. Also $\mu_L(R\mathcal E)=\mu_L(\mathcal E)$ since $R$ is
a graph automorphism.

If a pair satisfies the two inequalities in one configuration and
the reverse inequalities in another, then in passing from the first
configuration to the second, $U_x^{(i)}$ decreases and $U_{x+h}^{(i)}$
increases. By monotonicity some occupation within two steps of $x$
must decrease and some occupation within two steps of $x+h$ must
increase. The two sites lie in the same layer. All other observed
layers are at least $12$ steps away by \eqref{eq:pair-geometry},
leaving room for a path between the sites via the layer two steps
away. In
Section~\ref{sec:opposite-observations} we use such paths to prove
the following estimate.

\begin{lemma}[Rarity of opposite observations]\label{lem:opposite-observations}
Fix $K>0$ and take $d$ sufficiently large in terms of $\varepsilon,C,K$.
Let $W$ and $W+h$ be disjoint subsets of one parity. For every
coordinate $i$, residue $z$ modulo $12$ and reflection $R$ satisfying
\eqref{eq:pair-geometry}, and every $t\in[0,1]$, the event in \eqref{eq:opposite-observations} satisfies
\[
 \mu_L(\mathcal E)\le \exp\bigl(-Ne^{-d^{2/3}}\bigr).
\]
\end{lemma}

\begin{proof}[Deduction of Theorem~\ref{thm:repetition} from Lemmas~\ref{lem:variation}--\ref{lem:opposite-observations}]
Apply Lemma~\ref{lem:nearby-pairs} to the sets in
\eqref{eq:common-threshold} with $\alpha=c_\varepsilon/16$.
Thus $K$ depends only on $\varepsilon$. The pairs, the omitted direction
$i$ and the event $\mathcal E$ are all fixed before we sample $I$ from $\nu$.
For every $x\in W$ we have $x\in H$ and $x+h\in J$,
so failure of either strict inequality in
\eqref{eq:opposite-observations} requires an error of at least $\eta$
at one endpoint. Since both endpoints belong to $\mathcal G$,
\[
 \nu\bigl(U_x^{(i)}\le t\ \text{or}\ U_{x+h}^{(i)}\ge t\bigr)
 \le\frac{\mathbb E_\nu|U_x^{(i)}-a_x|
          +\mathbb E_\nu|U_{x+h}^{(i)}-a_{x+h}|}{\eta}
 \le\frac1{50}.
\]
By linearity of expectation the mean number of pairs for which either
inequality fails is at most $|W|/50$, even if the observations use
overlapping sets of occupations.
By Markov's inequality the probability that more than $|W|/10$
fail is at most $1/5$. Thus by Lemmas~\ref{lem:variation}
and~\ref{lem:opposite-observations},
\[
 \frac45\le\nu(\mathcal E)
 =\frac{\mu_L(\mathcal E\cap B)}{\mu_L(B)}
 \le\exp\bigl[-N\bigl(e^{-d^{2/3}}-2e^{-d^{3/4}}\bigr)\bigr]
 <\frac12.
\]
Indeed $2e^{-d^{3/4}}\le\tfrac12e^{-d^{2/3}}$ for all sufficiently
large $d$ and $Ne^{-d^{2/3}}\ge12^d e^{-d^{2/3}}\to\infty$.
This contradiction proves the theorem.
\end{proof}

\section{Why complete repetitions force variation}\label{sec:variation}

Here we deduce Lemma~\ref{lem:variation} from
Lemma~\ref{lem:conditioning}, proved in Section~\ref{sec:conditioning}.
The latter gives us a conditioning event $B$ on which the local
observations estimate the availability probabilities $a_x$. Our
task is to show that these probabilities vary substantially
\emph{within} a parity in the dominoes. We shall compare the spatial
mean $\bar a$ with the symmetric value $a_*$ of
Section~\ref{subsec:strategy-mean} in two ways. For the conditional
law $\nu=\mu_L(\,\cdot\mid B)$ we shall obtain
\[
 \delta_\varepsilon\le\bar a-a_*\le 12\mathcal V+o(1).
\]
The lower bound comes from favouring one parity in a trial law
(Section~\ref{subsec:mean-excess}). For the upper bound we use the
inequalities $M_b\le0\le M_c$ in each ordered domino $(b,c)$
(Section~\ref{subsec:signs-to-means}).

The variation $\mathcal V$ in \eqref{eq:variation} measures deviations
from a separate mean for each parity in each domino. How can we
compare the two means?
Suppose for a moment that $\mathbb E_\nu X_x=pa_x$ throughout a
domino $D=\{b,c\}$ and that $a_x$ is constant on each parity there. Then
$\mathbb E_\nu M_b=\mathbb E_\nu M_c$, since both blocks give weight
$3^d/2$ to each parity. If $M_b\le0\le M_c$ holds throughout the
support of $\nu$, this common expectation must vanish, so the two
parity means agree.

\subsection{From the signs of the blocks to neighbouring means}
\label{subsec:signs-to-means}

We make the preceding argument quantitative. Once we can compare
both parities with a single value in each domino, the overlap
estimate~\eqref{eq:domino-overlap} will let us compare $a_x$ with
the mean availability of its neighbours. To use the block signs in
this argument we first fix their order, leaving room to condition
further when we choose $B$.

Assume \eqref{eq:frequent-repetition}. For each $D\in\mathcal D$
order the two blocks as $b^-(D),b^+(D)$ and consider the event
\[
 F=\bigcap_{D\in\mathcal D}\{M_{b^-(D)}\le0\le M_{b^+(D)}\}.
\]
The $2^{|\mathcal D|}$ events cover $\mathcal C_{\mathcal D}$,
with possible overlaps at ties. Choose the orders maximising $\mu_L(F)$.
Then $\mu_L(F)\ge 2^{-|\mathcal D|}\mu_L(\mathcal C_{\mathcal D})$,
so by \eqref{eq:frequent-repetition},
\begin{equation}\label{eq:fixed-signs}
 \log\frac1{\mu_L(F)}
 \le Ne^{-d^{3/4}}+\frac{N\log2}{2\cdot3^d}
 \le \frac32 Ne^{-d^{3/4}}.
\end{equation}

For any law $\nu$ on $\Ind(T_L)$, with $a_x=\mathbb E_\nu A_x$, write
\[
 \Delta_x=\mathbb E_\nu X_x-pa_x,\qquad
 m_x=\frac1{2d}\sum_{y\sim x}a_y=\frac{\mathbb E_\nu S_x}{2d},
 \qquad \bar a=\frac1N\sum_xa_x.
\]
We shall take $\nu=\mu_L(\,\cdot\mid B)$ for a subevent $B$ of $F$.
Both $\Delta_x$ and $a_x-\mathbb E_\nu U_x$ vanish when $\nu=\mu_L$,
by \eqref{eq:resampling}. We need bounds on their
absolute values, averaged over $x$, after conditioning. Even with
these bounds we must still control the error in replacing $S_x$
inside the exponential by its mean, giving
\[
 (1+\lambda)^{-\mathbb E_\nu S_x}=e^{-2s m_x},
 \qquad s=d\log(1+\lambda).
\]
We shall choose $B$ so that
$N^{-1}\sum_x\operatorname{Var}_\nu(S_x/(2d))\le d^{-1/5}$.
The function $u\mapsto e^{-2su}$ on $[0,1]$ is $2s$-Lipschitz
and $s\le q$, which explains the scale $qd^{-1/10}$ in the
following lemma, proved in Section~\ref{sec:conditioning}.

\begin{lemma}[Conditioning and local observations]\label{lem:conditioning}
For every event $B$ with $\mu_L(B)\ge\exp(-2Ne^{-d^{3/4}})$,
the law $\nu=\mu_L(\,\cdot\mid B)$ satisfies
\[
 \frac1N\sum_x|\Delta_x|\le 2e^{-d^{3/4}/2}.
\]
For any event $F$ with $\mu_L(F)\ge\exp(-\tfrac32 Ne^{-d^{3/4}})$,
there is such a $B\subseteq F$ for which
\[
 \frac1N\sum_x|a_x-e^{-2s m_x}|\le 3q d^{-1/10},\qquad
 \frac1N\sum_x\max_{1\le i\le d}
     \mathbb E_\nu|U_x^{(i)}-a_x|\le 5q d^{-1/10}.
\]
\end{lemma}

The equations $a_x=e^{-2s m_x}$ have a unique constant solution
\[
 a_x=a_*\quad\text{for every }x,\qquad a_*=e^{-2s a_*}.
\]
Indeed $u\mapsto e^{-2su}$ decreases continuously from $1$ to
$e^{-2s}$ on $[0,1]$, so it has a unique fixed point $a_*\in(0,1)$.
For each $x$, the fixed point $a_*$ lies between $m_x$ and
$e^{-2s m_x}$. Thus if $a_x$ is close to both, it is close to $a_*$.
The next lemma, proved in Section~\ref{subsec:mean-excess}, shows
that the spatial mean exceeds $a_*$ by a fixed amount.

\begin{lemma}[Excess mean availability]\label{lem:mean-excess}
There is a constant $\delta_\varepsilon>0$ such that for every event
$B$ with $\mu_L(B)\ge\exp(-2Ne^{-d^{3/4}})$, the mean availability
under $\nu=\mu_L(\,\cdot\mid B)$ satisfies
\[
 \bar a\ge a_*+\delta_\varepsilon.
\]
\end{lemma}

\begin{proof}[Deduction of Lemma~\ref{lem:variation} from Lemmas~\ref{lem:conditioning} and~\ref{lem:mean-excess}]
Apply Lemma~\ref{lem:conditioning} to $F$ in \eqref{eq:fixed-signs}.
Then $B\subseteq F\subseteq\mathcal C_{\mathcal D}$ has the required
probability and $\nu=\mu_L(\,\cdot\mid B)$ satisfies the observation
bound in \eqref{eq:variation-conclusion}. It remains to bound
$\mathcal V$ from below. We first bound the difference between the
two parity means of each domino in terms of the deviations from
these means and the errors $\Delta_x$.

For each domino $D$ write
\[
 c_D=\tfrac12(\bar a_D^E+\bar a_D^O),\qquad
 v_D=\tfrac12(\bar a_D^E-\bar a_D^O),
 \qquad\text{so that}\quad \bar a_D^{P_x}=c_D+\sigma_xv_D.
\]
For either block $b$ of $D$, Lemma~\ref{lem:weighted-cover} gives
$\sum_x \sigma_x w_b(x)\bar a_D^{P_x}=3^dv_D$. Thus
\begin{equation}\label{eq:signed-mean}
 \frac{\mathbb E_\nu M_b}{p}
 =3^dv_D+\sum_x\sigma_x w_b(x)(a_x-\bar a_D^{P_x})
        +\frac1p\sum_x\sigma_x w_b(x)\Delta_x.
\end{equation}
The first term is the same for the two blocks. We use the block
whose expected signed occupation is on the other side of zero,
allowing equality. If $v_D\ge0$ take $b=b^-(D)$, and if $v_D<0$
take $b=b^+(D)$.
As $B\subseteq F$, in either case $v_D\,\mathbb E_\nu M_b\le0$.
Thus by \eqref{eq:signed-mean} and $w_b\le w_D$,
\[
 3^d|v_D|\le\left|\frac{\mathbb E_\nu M_b}{p}-3^dv_D\right|
 \le\sum_xw_D(x)\left(|a_x-\bar a_D^{P_x}|+\frac{|\Delta_x|}{p}\right).
\]
Summing over $D$ and using \eqref{eq:domino-cover} and
\eqref{eq:variation} gives
\begin{equation}\label{eq:parity-gap}
 3^d\sum_{D\in\mathcal D}|v_D|
 \le N\mathcal V+\frac1p\sum_x|\Delta_x|.
\end{equation}
We can now compare both parities with the same number $c_D$.
Since $|\bar a_D^{P_x}-c_D|=|v_D|$ and $\sum_x w_D(x)=2\cdot3^d$,
\eqref{eq:parity-gap} gives
\[
 \sum_{D\in\mathcal D}\sum_xw_D(x)|a_x-c_D|
 \le N\mathcal V+2\cdot3^d\sum_{D\in\mathcal D}|v_D|
 \le 3N\mathcal V+\frac2p\sum_x|\Delta_x|.
\]

For each edge $xy$, multiply $|a_x-a_y|\le|a_x-c_D|+|a_y-c_D|$
by $\min\{w_D(x),w_D(y)\}$ and sum over $D$. By
\eqref{eq:domino-overlap},
\[
 \tfrac12|a_x-a_y|\le
 \sum_{D\in\mathcal D}\bigl(w_D(x)|a_x-c_D|+w_D(y)|a_y-c_D|\bigr).
\]
Each site occurs $2d$ times at each end of the $2dN$ ordered edges.
Hence
\begin{equation}\label{eq:edge-variation}
 \begin{aligned}
 \frac1N\sum_x|a_x-m_x|
 &\le\frac1{2dN}\sum_x\sum_{y\sim x}|a_x-a_y|\\
 &\le\frac4N\sum_{D\in\mathcal D}\sum_x w_D(x)|a_x-c_D|
 \le 12\mathcal V+\frac8{Np}\sum_x|\Delta_x|.
 \end{aligned}
\end{equation}

Since $u\mapsto e^{-2su}$ is decreasing and fixes $a_*$,
the point $a_*$ lies between $m_x$ and $e^{-2s m_x}$ for every $x$.
Thus $|a_x-a_*|\le|a_x-m_x|+|a_x-e^{-2s m_x}|$. Averaging and using
\eqref{eq:edge-variation} and Lemma~\ref{lem:conditioning} gives
\begin{equation}\label{eq:variation-bound}
 \bar a-a_*\le\frac1N\sum_x|a_x-a_*|
 \le 12\mathcal V+\frac{16}{p}e^{-d^{3/4}/2}+3q d^{-1/10}.
\end{equation}
Since $1/p=1+d/q$ and $e/2+\varepsilon\le q\le C\log d$, the last
two terms sum to at most $\delta_\varepsilon/4$ for all sufficiently
large $d$. Lemma~\ref{lem:mean-excess} now gives
$\mathcal V\ge\delta_\varepsilon/16$, as required with
$c_\varepsilon=\delta_\varepsilon/16$.
\end{proof}

\subsection{The gain from favouring one parity}\label{subsec:mean-excess}

The lower bound in Lemma~\ref{lem:mean-excess} must hold for the
particular $B$ chosen to control the local observations. In fact
the mean availability under $\nu=\mu_L(\,\cdot\mid B)$ exceeds the
symmetric value $a_*$ by a fixed amount for \emph{every} $B$ with
$\mu_L(B)\ge\exp(-2Ne^{-d^{3/4}})$.
We shall obtain a lower bound on the free energy by varying the
occupation probability on one parity, and an upper bound in terms of
$\bar a$. We need only the first assertion of
Lemma~\ref{lem:conditioning}, proved in Section~\ref{sec:conditioning},
to relate the mean occupation under $\nu$ to $\bar a$.

Write $Z=Z_{T_L}(\lambda)$ and $\ell=\log(1+\lambda)$, so $s=d\ell$.
We normalise by $N\ell$, the logarithm of the partition function if
all subsets of $T_L$ are allowed. For a law $\pi$ on $\Ind(T_L)$
and a law $\tau$ of full support, write
\[
 H(\pi)=-\sum_I\pi(I)\log\pi(I),\qquad
 D(\pi\Vert\tau)=\sum_{I:\,\pi(I)>0}\pi(I)\log\frac{\pi(I)}{\tau(I)}
\]
for the entropy and relative entropy, with $0\log0=0$.
The inequality $-\log t\ge1-t$ gives
$D(\pi\Vert\tau)\ge\sum_{I:\,\pi(I)>0}(\pi(I)-\tau(I))\ge0$.
Substituting $\mu_L(I)=\lambda^{|I|}/Z$ gives the Gibbs variational
identity
\begin{equation}\label{eq:gibbs-variation}
 \mathcal F_\lambda(\pi):=H(\pi)+(\log\lambda)\mathbb E_\pi|I|
 =\log Z-D(\pi\Vert\mu_L).
\end{equation}
Consequently any trial law gives a lower bound on $\log Z$.
Moreover, $\nu(I)/\mu_L(I)=1/\mu_L(B)$ on $B$, so
\[
 \mathcal F_\lambda(\nu)=\log Z-\log\frac1{\mu_L(B)}.
\]
This is why an upper bound on $\mathcal F_\lambda(\nu)$ will give
an upper bound on $\log Z$ with only a small error.

How should we choose the trial law? Once the occupied set on one
parity $P$ is fixed, any subset of the available sites off $P$ may
be occupied. If there are $k$ such sites, their partition function is
$(1+\lambda)^k$. By the same variational identity their conditional
contribution to the free energy is maximised by occupying them
independently with probability $p$, giving $k\ell$. Indeed, writing a
configuration probability as the product of the marginal probability
on $P$ and the conditional probability off $P$ splits the entropy into
the marginal entropy and the mean conditional entropy.

For $P\in\{E,O\}$ and $0\le u\le1$, let $\tau_{P,u}$ occupy sites
of $P$ independently with probability $pu$ and use this maximising
conditional law off $P$. Each site off $P$ is available with probability
$(1-pu)^{2d}$. Thus, writing $h(t)=-t\log t-(1-t)\log(1-t)$, we have
\[
 \mathcal F_\lambda(\tau_{P,u})
 =\frac N2\left[h(pu)+pu\log\lambda+\ell(1-pu)^{2d}\right].
\]
For $0<u<1$ the derivative of $h(pu)+pu\log\lambda$ is
$p\log((1+\lambda(1-u))/u)>0$. Thus decreasing $u$ reduces the
contribution from $P$ and increases the mean availability off $P$.
The contribution from $P$ after normalisation
is $\tfrac12u(1-\log u)$ up to an error of at most $\lambda/2$,
as we verify below. The other contribution is at least
$\tfrac12 e^{-2su}$ by concavity of the logarithm.

For the upper bound we use the same trial laws to bound the entropy
of $\nu$ by $\mathbb E_\nu[-\log\tau_{P,u}(I)]$ for $u>0$.
The contribution from $P$ then depends only on $\mathbb E_\nu|I\cap P|$,
since $\tau_{P,u}$ is a product law on $P$. Averaging over $P=E,O$
gives $\mathbb E_\nu|I|/2$, close to the trial mean $Npu/2$ if we
take $u=\bar a$ by Lemma~\ref{lem:conditioning}. Off $P$ we again
get $\ell$ per available site, and their expected number averages to
$N\bar a/2$. Thus the two bounds have the same first contribution
at $u=\bar a$, up to small errors, but the second contribution in
the upper bound is $\bar a/2$. This leads to the functions
\[
 G(u)=\tfrac12 u(2-\log u),\qquad
 \Psi_s(u)=\tfrac12\bigl[u(1-\log u)+e^{-2su}\bigr]
 \qquad(0\le u\le1).
\]

For the unconditioned law, $pa_*$ and $G(a_*)$ are precisely the
lower bounds of Davies, Jenssen, Perkins and Roberts~\cite[Theorems~3 and~4]{DJPR}
for the occupation density and normalised log partition function
on triangle-free graphs of maximum degree $2d$. The positive solution
of $ye^y=2s$ in their bounds is $y=2sa_*$, so $py/(2s)=pa_*$
and $(y^2+2y)/(4s)=G(a_*)$. We shall use the bipartition to obtain a
strict gain over $G(a_*)$ large enough to force an excess in mean
availability even after conditioning on $B$.

\begin{lemma}[Free-energy comparison]\label{lem:free-energy}
If $\mu_L(B)\ge\exp(-2Ne^{-d^{3/4}})$ and $\nu=\mu_L(\,\cdot\mid B)$, then
\begin{equation}\label{eq:free-energy-comparison}
 \max_{0\le u\le1}\Psi_s(u)-\lambda
 \le\frac{\log Z}{N\ell}\le G(\bar a)+\lambda.
\end{equation}
\end{lemma}

\begin{proof}[Deduction of Lemma~\ref{lem:mean-excess} from Lemma~\ref{lem:free-energy}]
At $u=a_*$ the two functions in Lemma~\ref{lem:free-energy} agree,
since $e^{-2sa_*}=a_*$.
To force $\bar a>a_*$ we shall increase the lower bound by varying
the occupation probability on $P$.
For $0<u<1$ we have
\[
 \Psi_s'(u)=-\tfrac12\log u-se^{-2su},\qquad
 \Psi_s''(u)=-\frac1{2u}+2s^2e^{-2su}.
\]
Thus
\begin{equation}\label{eq:critical-curvature}
 \Psi_s'(a_*)=0,\qquad
 \Psi_s''(a_*)=\frac{(2sa_*)^2-1}{2a_*}.
\end{equation}
Since $(2sa_*)e^{2sa_*}=2s$ and $y\mapsto ye^y$ is strictly increasing
for $y\ge0$, we have $2sa_*>1$ precisely when $s>e/2$. In this range
\eqref{eq:critical-curvature} shows that $a_*$ is a strict local
minimum of $\Psi_s$, so
\[
 \max_{0\le u\le1}\Psi_s(u)>\Psi_s(a_*)=G(a_*).
\]

The change of curvature has an interpretation in terms of the
availability equations. Write $f_s(u)=e^{-2su}$. If the availability
probabilities are constant on each parity, with values $a,b$, the
equations $a_x=e^{-2s m_x}$ reduce to $a=f_s(b)$ and $b=f_s(a)$.
Thus applying $f_s$ twice takes us back to the first parity.
The derivative above can be written as
\[
 \Psi_s'(u)=\tfrac12\log\frac{f_s(f_s(u))}{u},
 \qquad
 \Psi_s''(a_*)=\frac{f_s'(a_*)^2-1}{2a_*}.
\]
So the symmetric value becomes a strict local minimum as soon as
the absolute slope of $f_s$ there exceeds one. The free-energy
comparison gives a conclusion about the actual conditional law
without assuming constancy on either parity.

We need a gain depending only on $\varepsilon$. As
\[
 0\le q-s=d\bigl(\lambda-\log(1+\lambda)\bigr)
 \le\frac{q^2}{2d}\le\frac{C^2\log^2 d}{2d},
\]
we have $s\ge e/2+\varepsilon/2$ for all sufficiently large $d$.
Writing $a_*(s)$ for the fixed point, we claim that
\[
 \gamma_\varepsilon:=
 \inf_{s\ge e/2+\varepsilon/2}
 \left(\max_{0\le u\le1}\Psi_s(u)-G(a_*(s))\right)>0.
\]
Indeed, $(2sa_*)e^{2sa_*}=2s$ shows that $2sa_*$ varies continuously
with $s$ and tends to infinity as $s\to\infty$. Thus $a_*(s)$ is
continuous and tends to zero. The maximum of $\Psi_s$ over $[0,1]$
is continuous in $s$ by joint continuity and compactness. Hence the
difference in the infimum is continuous and strictly positive, and
its lower limit at infinity is at least $1/2$ since $\Psi_s(0)=1/2$
and $G(0)=0$. This proves the claim.

Applying \eqref{eq:free-energy-comparison} to $B$ and using
$\lambda\le C(\log d)/d$, for all sufficiently large $d$ we have
\[
 G(\bar a)-G(a_*)\ge\gamma_\varepsilon-2\lambda
 \ge\gamma_\varepsilon/2.
\]
As $G'(u)=\tfrac12(1-\log u)$ is positive and decreasing on $(0,1]$,
we have $\bar a>a_*$ and
\[
 G(\bar a-a_*)\ge G(\bar a)-G(a_*)\ge\gamma_\varepsilon/2.
\]
Indeed, an increment of $G$ of a given length is largest starting
at zero. This proves the lemma with
$\delta_\varepsilon=G^{-1}(\gamma_\varepsilon/2)>0$.
\end{proof}

\begin{proof}[Proof of Lemma~\ref{lem:free-energy}]
Fix $P\in\{E,O\}$ and $0<u\le1$. The trial law $\tau_{P,u}$ gives
positive probability to every independent set. For any law $\pi$,
expanding $D(\pi\Vert\tau_{P,u})$ and using \eqref{eq:gibbs-variation}
gives
\[
 \mathbb E_\pi\log\frac{\lambda^{|I|}}{\tau_{P,u}(I)}
 =\mathcal F_\lambda(\pi)+D(\pi\Vert\tau_{P,u})
 =\log Z-D(\pi\Vert\mu_L)+D(\pi\Vert\tau_{P,u}).
\]
Taking $\pi=\tau_{P,u}$ for the lower bound and $\pi=\nu$ for the
upper bound, and recalling that $D(\nu\Vert\mu_L)=\log(1/\mu_L(B))$,
we obtain
\begin{equation}\label{eq:trial-bounds}
 \mathbb E_{\tau_{P,u}}\log\frac{\lambda^{|I|}}{\tau_{P,u}(I)}
 \le \log Z
 \le \mathbb E_\nu\log\frac{\lambda^{|I|}}{\tau_{P,u}(I)}
        +\log\frac1{\mu_L(B)}.
\end{equation}

Each available site outside $P$ contributes $\ell$ to the logarithm,
whether occupied or vacant, since $\lambda/p=1/(1-p)=1+\lambda$.
In $P$ the corresponding factors are $\lambda/(pu)$ for an occupied
site and $1/(1-pu)$ for a vacant site. Thus
\begin{equation}\label{eq:trial-ratio}
 \log\frac{\lambda^{|I|}}{\tau_{P,u}(I)}
 =\ell\sum_{x\notin P} A_x
 +\frac N2\log\frac1{1-pu}
 +|I\cap P|\log\frac{1+\lambda(1-u)}u.
\end{equation}

Under $\tau_{P,u}$, the mean of $|I\cap P|$ is $Npu/2$. Substituting
this value in the last two terms of \eqref{eq:trial-ratio} and dividing
by $N\ell$, we estimate the contribution from $P$ by
\[
 \frac{p}{2\ell}u(1-\log u)
 \le \frac1{2\ell}\left(\log\frac1{1-pu}
              +pu\log\frac{1+\lambda(1-u)}u\right)
 \le \tfrac12 u(1-\log u)+\tfrac12 pu.
\]
Indeed, the tangent at zero and the chord on $[0,1]$ give
$pu\le-\log(1-pu)\le u\ell$ by convexity. Also
$0\le\log(1+\lambda(1-u))\le\ell$ and $p\le\ell\le\lambda$.
As $p/\ell\ge p/\lambda=1-p$ and $0\le u(1-\log u)\le1$, the middle
expression differs from $\tfrac12 u(1-\log u)$ by at most $p/2\le\lambda/2$.

In the lower bound of \eqref{eq:trial-bounds}, each site outside $P$
is available with probability $(1-pu)^{2d}$ since its $2d$ neighbours
are occupied independently under $\tau_{P,u}$. By concavity of the
logarithm, $\log(1-pu)\ge u\log(1-p)$, so
$(1-pu)^{2d}\ge(1-p)^{2du}=e^{-2su}$.
Thus for $0<u\le1$, and by continuity also for $u=0$,
\[
 \frac{\log Z}{N\ell}
 \ge \tfrac12(1-pu)^{2d}+\tfrac12 u(1-\log u)-\tfrac\lambda2
 \ge \Psi_s(u)-\tfrac\lambda2.
\]

For the upper bound of \eqref{eq:trial-bounds}, average
\eqref{eq:trial-ratio} over $P=E,O$ and take expectations under $\nu$.
The mean of $|I\cap P|$ is now $\mathbb E_\nu|I|/2$.
We take $u=\bar a$, since Lemma~\ref{lem:conditioning} gives
\[
 \left|\frac1N\mathbb E_\nu|I|-p\bar a\right|
 \le\frac1N\sum_x|\Delta_x|\le 2e^{-d^{3/4}/2}.
\]
Every site is available or has an occupied (hence available)
neighbour, so $\bar a\ge1/(2d+1)>0$.

The first term of \eqref{eq:trial-ratio} averages to $N\ell\bar a/2$,
so it contributes $u/2$ after normalisation.
Using $G(u)=u/2+\tfrac12 u(1-\log u)$ gives
\[
 \begin{aligned}
 \frac{\log Z}{N\ell}
 &\le G(u)+\frac\lambda2
   +\frac{\mathbb E_\nu|I|/N-pu}{2\ell}
       \log\frac{1+\lambda(1-u)}u
   +\frac1{N\ell}\log\frac1{\mu_L(B)}\\
 &\le G(u)+\frac\lambda2
   +\frac{e^{-d^{3/4}/2}\log(4d+2)+2e^{-d^{3/4}}}{\ell}.
 \end{aligned}
\]
Here we used Lemma~\ref{lem:conditioning}, the hypothesis on $\mu_L(B)$
and $1\le(1+\lambda(1-u))/u\le 2(2d+1)$ since
$u\ge1/(2d+1)$ and $\lambda\le1$.
As $\ell\ge p\ge1/(2d)$ and $\lambda\ge1/d$, the last fraction is
at most $1/(2d)\le\lambda/2$ for all sufficiently large $d$.
\end{proof}

\section{Conditioning and neighbourhood counts}\label{sec:conditioning}

Lemma~\ref{lem:conditioning} allows us to obtain accurate local
estimates of availability while retaining the sign constraints
imposed in Section~\ref{subsec:signs-to-means}. We prove it here for
an arbitrary event $F$ of the stated probability. The main
difficulty is that the resampling identities~\eqref{eq:resampling}
hold under $\mu_L$, whereas our estimates are needed under a law
conditioned on an event that can involve the entire torus.

There are two distinct errors to control. First we show that the
identities still hold approximately in expectation, on average over
the sites, after conditioning on \emph{any} event of sufficient
probability. In particular this will give the occupation estimate
used in the free-energy comparison. We do this by bounding signed
sums of the errors before conditioning (Section~\ref{subsec:conditional-means}).

Second, to estimate $a_x$ from one configuration we need the
observation itself to fluctuate little. We pass to a subevent of
the prescribed event $F$ by specifying the neighbourhood counts
approximately. The averaging over neighbours allows us to do this
with sufficiently few choices (Section~\ref{subsec:count-cover}).
Finally we show that omitting any one direction changes the
observation very little on average, so that we can leave layers
unobserved for the paths of Section~\ref{sec:opposite-observations}.

We start with all $d$ directions, using
$U_x=(1+\lambda)^{-S_x}=\mu_L(A_x=1\mid I\cap P_x)$ by
\eqref{eq:resampling}.
For an event $B$ of positive probability write
\[
 \nu=\mu_L(\,\cdot\mid B),\qquad
 \rho(B)=\frac1N\log\frac1{\mu_L(B)}.
\]
We shall bound the errors
$\Delta_x=\mathbb E_\nu(X_x-pA_x)$ and
$a_x-\mathbb E_\nu U_x=\mathbb E_\nu(A_x-U_x)$ in terms of
$\rho(B)$, the loss in free energy per site from conditioning on $B$
by \eqref{eq:gibbs-variation}.

The factor $2d$ in the second estimate below arises because changing
one occupation can affect the availability of all its neighbours.

\begin{lemma}[Effect of conditioning]\label{lem:conditional-means}
For every event $B$ of positive probability,
\[
 \frac1N\sum_x|\Delta_x|\le\sqrt{\rho(B)},\qquad
 \frac1N\sum_x|a_x-\mathbb E_\nu U_x|\le 2d\sqrt{\rho(B)}.
\]
\end{lemma}

For the second step, how many approximations to $(S_x/(2d))_x$ can
we afford? If the events corresponding to the approximations cover
$F$, the most probable one has probability at least $\mu_L(F)$
divided by their number. We need to keep $\rho(B)\le 2e^{-d^{3/4}}$
when $\rho(F)$ may already be $\tfrac32e^{-d^{3/4}}$. Thus we want
a family of approximations whose logarithmic size is at most
$\tfrac12 Ne^{-d^{3/4}}$. The error is measured in mean square so
that fixing one approximation will bound the average variance of
the neighbourhood counts after normalisation.

\begin{lemma}[Approximation of neighbourhood counts]\label{lem:count-cover}
There is a set $\mathcal R\subseteq\mathbb R^{T_L}$ with
$\log|\mathcal R|\le\tfrac12 Ne^{-d^{3/4}}$ such that for every
$I\in\Ind(T_L)$ some $v\in\mathcal R$ satisfies
\begin{equation}\label{eq:count-approximation}
 \frac1N\sum_x\left(\frac{S_x(I)}{2d}-v_x\right)^2\le d^{-1/5}.
\end{equation}
\end{lemma}

\begin{proof}[Deduction of Lemma~\ref{lem:conditioning} from Lemmas~\ref{lem:conditional-means} and~\ref{lem:count-cover}]
If $\rho(B)\le 2e^{-d^{3/4}}$, then
$\sqrt{\rho(B)}\le 2e^{-d^{3/4}/2}$, so
Lemma~\ref{lem:conditional-means} gives the first assertion.
For the second, take $F$ with $\rho(F)\le\tfrac32 e^{-d^{3/4}}$.
For each $v\in\mathcal R$ let $B_v$ be the event of configurations
in $F$ satisfying \eqref{eq:count-approximation}. These events cover
$F$ by Lemma~\ref{lem:count-cover}. Taking $B=B_v$ with $\mu_L(B_v)$
maximal gives $\mu_L(B)\ge\mu_L(F)/|\mathcal R|$, so
\[
 \rho(B)\le\rho(F)+\frac1N\log|\mathcal R|\le 2e^{-d^{3/4}}.
\]
Under $\nu$ the mean $m_x$ of $S_x/(2d)$ minimises the expected
squared error. Taking expectations in \eqref{eq:count-approximation}
therefore gives
\[
 \frac1N\sum_x\operatorname{Var}_\nu\!\left(\frac{S_x}{2d}\right)
 =\frac1N\sum_x\mathbb E_\nu
       \left[\left(\frac{S_x}{2d}-m_x\right)^2\right]\le d^{-1/5}.
\]
Since $U_x=e^{-2s S_x/(2d)}$ and $t\mapsto e^{-2st}$ is
$2s$-Lipschitz on $[0,1]$, Cauchy--Schwarz and $s\le q$ give
\begin{equation}\label{eq:full-observation}
 \frac1N\sum_x\mathbb E_\nu|U_x-e^{-2s m_x}|
 \le \frac{2s}N\sum_x\mathbb E_\nu
        \left|\frac{S_x}{2d}-m_x\right|
 \le 2q d^{-1/10}.
\end{equation}
Combining this with Lemma~\ref{lem:conditional-means} gives
\begin{equation}\label{eq:mean-response}
 \frac1N\sum_x|a_x-e^{-2s m_x}|
 \le 2d\sqrt{\rho(B)}+2q d^{-1/10}
 \le \tfrac52 q d^{-1/10},
\end{equation}
where we used $\rho(B)\le 2e^{-d^{3/4}}$ and $q\ge1$.

It remains to bound the effect of omitting direction $i$. The choice
of $i$ in Section~\ref{subsec:nearby-observations} comes after we
have discarded sites with large expected errors, so we must control
the maximum over $i$ at each site before averaging over $x$. We lose
the two terms for $y=x\pm e_i$ in $S_x$. For each remaining $y$,
the product in \eqref{eq:local-observation} can differ from $A_y$
only if $y+e_i$ or $y-e_i$ is occupied. Thus
\[
 |S_x^{(i)}-S_x|\le 2+\sum_{y\sim_i x}(X_{y+e_i}+X_{y-e_i}).
\]
The $4(d-1)$ sites $x\pm e_j\pm e_i$ with $j\ne i$ are distinct
and at distance two from $x$. Using $\mathbb E_\nu X_z\le p+|\Delta_z|$,
we sum the $p$ terms over these sites alone and the $|\Delta_z|$
terms over all sites at distance two. This gives the uniform bound
\[
 \max_i\mathbb E_\nu|S_x^{(i)}-S_x|
 \le 2+4dp+\sum_{z:\,\operatorname{dist}_{T_L}(x,z)=2}|\Delta_z|.
\]
Each $z$ is at distance two from $2d+4\binom d2=2d^2$ sites $x$.
As $t\mapsto(1+\lambda)^{-t}$ is $\lambda$-Lipschitz for $t\ge0$,
Lemma~\ref{lem:conditional-means} gives
\[
 \frac1N\sum_x\max_i\mathbb E_\nu|U_x^{(i)}-U_x|
 \le\lambda\bigl(2+4dp+2d^2\sqrt{\rho(B)}\bigr)
 \le\tfrac12 q d^{-1/10},
\]
since $\lambda=q/d$, $dp\le q\le C\log d$ and
$\rho(B)\le 2e^{-d^{3/4}}$. Finally,
\[
 \max_i\mathbb E_\nu|U_x^{(i)}-a_x|
 \le \max_i\mathbb E_\nu|U_x^{(i)}-U_x|
      +\mathbb E_\nu|U_x-e^{-2s m_x}|+|e^{-2s m_x}-a_x|.
\]
Averaging over $x$ and using \eqref{eq:full-observation}
and \eqref{eq:mean-response} gives
\[
 \frac1N\sum_x\max_i\mathbb E_\nu|U_x^{(i)}-a_x|
 \le\bigl(\tfrac12+2+\tfrac52\bigr)q d^{-1/10}
 =5q d^{-1/10}.\qedhere
\]
\end{proof}

\subsection{Signed sums and bounded differences}\label{subsec:conditional-means}

In Lemma~\ref{lem:conditional-means} we wish to bound the sum of
the absolute errors in the conditional means. We can choose a sign
at each site so that these errors add without cancellation. The
signs depend on the law $\nu$, so they are fixed before we draw a
configuration. It therefore suffices to bound the expectation of
each signed sum separately. As $B$ may depend on both parities,
we bound exponential moments under $\mu_L$ given one parity and
average over that parity before conditioning on $B$. We use
McDiarmid's bounded differences inequality~\cite{McDiarmid} and
include its proof using Hoeffding's exponential moment
bound~\cite{Hoeffding}.

\begin{lemma}[Bounded differences]\label{lem:bounded-differences}
Let $Y=f(Z_1,\ldots,Z_n)$, where $Z_1,\ldots,Z_n$ are independent
finite-valued random variables and changing any one coordinate
changes $f$ by at most $c>0$. Then
\[
 \mathbb E e^{t(Y-\mathbb E Y)}\le e^{nc^2t^2/8}
 \quad(t\in\mathbb R),\qquad
 \mathbb P(Y-\mathbb E Y\ge r)\le e^{-2r^2/(nc^2)}
 \quad(r\ge0).
\]
\end{lemma}

\begin{proof}[Proof of Lemma~\ref{lem:conditional-means}]
Fix $P\in\{E,O\}$ and signs $\theta_x\in\{-1,1\}$ for $x\in T_L$.
Let $Y$ be either of the sums
\[
 \sum_{y\notin P}\theta_y(X_y-pA_y),\qquad
 \frac1{2d}\sum_{x\in P}\theta_x(A_x-U_x).
\]
Under $\mu_L$, given $I\cap P$, the $N/2$ occupations $X_y$ with
$y\notin P$ are independent and $Y$ has conditional mean zero by
\eqref{eq:resampling}. All $A_y$ with $y\notin P$ are fixed, so
all $U_x$ with $x\in P$ are fixed too. Changing one $X_y$ changes
the first sum by at most one. It affects at most $2d$ indicators
$A_x$ in the second sum, so this sum also changes by at most one.
Lemma~\ref{lem:bounded-differences} thus gives
\[
 \mathbb E_{\mu_L}[e^{tY}\mid I\cap P]\le e^{Nt^2/16},
 \qquad \mathbb E_{\mu_L}e^{tY}\le e^{Nt^2/16}.
\]
For $t>0$, Jensen's inequality gives
\[
 \frac{\mathbb E_\nu Y}N
 \le \frac1{Nt}\log\mathbb E_\nu e^{tY}
 \le \frac1{Nt}\log\frac{\mathbb E_{\mu_L}e^{tY}}{\mu_L(B)}
 \le \frac{\rho(B)}t+\frac{t}{16}.
\]
The infimum over $t>0$ is $\tfrac12\sqrt{\rho(B)}$, including when
$\rho(B)=0$. Maximising $\mathbb E_\nu Y$ over the signs for each
of the two sums gives
\[
 \sum_{y\notin P}|\Delta_y|\le \tfrac N2\sqrt{\rho(B)},\qquad
 \frac1{2d}\sum_{x\in P}|a_x-\mathbb E_\nu U_x|
 \le \tfrac N2\sqrt{\rho(B)}.
\]
Summing over $P=E,O$ proves both assertions.
\end{proof}

\begin{proof}[Proof of Lemma~\ref{lem:bounded-differences}]
For a mean-zero random variable $W$ in an interval of length $c$,
we have $\log\mathbb E e^{tW}\le c^2t^2/8$. Indeed, the left side
and its first derivative vanish at zero. Its second derivative is
the variance of $W$ under the law obtained by weighting by $e^{tW}$
and normalising. This variance is at most $c^2/4$ by measuring
squared deviations from the midpoint of the interval.

Write $Y_0=\mathbb E Y$ and $Y_j=\mathbb E[Y\mid Z_1,\ldots,Z_j]$.
Given $Z_1,\ldots,Z_{j-1}$, the difference $Y_j-Y_{j-1}$ has mean
zero. By independence, for every value of $Z_j$ we average $f$ over
the same law of the remaining coordinates. Thus changing $Z_j$
changes $Y_j$ by at most $c$. Applying the preceding bound to
$Y_j-Y_{j-1}$ gives
\[
 \mathbb E[e^{t(Y_j-Y_0)}\mid Z_1,\ldots,Z_{j-1}]
 \le e^{t(Y_{j-1}-Y_0)+c^2t^2/8}.
\]
Taking expectations and iterating gives the exponential moment bound
since $Y_n=Y$. Markov's inequality with $t=4r/(nc^2)$ gives the
tail bound.
\end{proof}

\subsection{Neighbourhood averages and return probabilities}\label{subsec:count-cover}

In Lemma~\ref{lem:count-cover} we need a small family of vectors
approximating the normalised neighbourhood counts of every
configuration. This will let us condition on a single approximation
in Lemma~\ref{lem:conditioning}. The counts are averages of the
availability indicators. Averaging suppresses the components in
eigenspaces with small absolute eigenvalues, so we only have to
cover a ball in the remaining subspace. To bound its dimension we
compare the contribution of the remaining eigenvalues to the trace
of an even power with the return probability of a simple random walk.

\begin{proof}[Proof of Lemma~\ref{lem:count-cover}]
For functions on $T_L$ write
\[
 \|f\|_2^2=\frac1N\sum_x |f_x|^2,\qquad
 (\mathcal K f)_x=\frac1{2d}\sum_{y\sim x}f_y.
\]
Put $\zeta=d^{-1/10}$. For every configuration $I$ the vector
$A=(A_x(I))_x$ satisfies $\|A\|_2\le1$ and $(\mathcal K A)_x=S_x(I)/(2d)$.
Thus \eqref{eq:count-approximation} asks for $v\in\mathcal R$ with
$\|\mathcal K A-v\|_2\le\zeta$.

Let $V$ be the sum of the real eigenspaces of $\mathcal K$ with eigenvalues
of absolute value greater than $\zeta/2$, and let $\Pi$ be the
orthogonal projection onto $V$. The operator $\mathcal K$ is symmetric and
$\|\mathcal K f\|_2\le\|f\|_2$ by Cauchy--Schwarz. Hence for $\|f\|_2\le1$,
\[
 \|\Pi \mathcal K f\|_2\le1,\qquad
 \|\mathcal K f-\Pi \mathcal K f\|_2\le(\zeta/2)\|f\|_2\le\zeta/2.
\]
It therefore suffices to cover the unit ball of $V$ by balls of
radius $\zeta/2$.

We shall bound $\dim V/N$ by $2^{-k}$ for
$k=\lfloor d\zeta^2/16\rfloor$. This choice makes $k$ of order
$d^{4/5}$ while keeping the return probability at most
$2^{-k}(\zeta/2)^{2k}$, as we now show.
The operator $\mathcal K$ is the transition matrix of simple random
walk on $T_L$. By translation invariance every diagonal entry of
$\mathcal K^{2k}$ equals the probability that a walk from zero returns
to zero after $2k$ steps.
As the trace is the sum of the $2k$th powers of the eigenvalues of
$\mathcal K$, we have
\[
 \frac{\dim V}{N}\left(\frac\zeta2\right)^{2k}
 \le \frac1N\operatorname{tr}(\mathcal K^{2k})
 =(\mathcal K^{2k})_{0,0}.
\]
At a return the signed displacement in each coordinate is a multiple
of $L$, possibly nonzero for a walk winding around the torus.
Since $L$ is even, the total number of steps in each coordinate
must be even.
Thus we can pair the $2k$ steps so that the two steps in
each pair use the same coordinate. For a fixed pairing the probability
that the coordinates agree in every pair is $d^{-k}$, as the coordinates
of the steps are independent and uniform on $\{1,\ldots,d\}$.
There are at most $(2k)^k$ pairings, since at each stage we have at
most $2k$ choices of partner for the first unpaired step. Hence by
the union bound
\[
 \frac{\dim V}{N}
 \le \left(\frac{2}{\zeta}\right)^{2k}(2k)^k d^{-k}
 =\left(\frac{8k}{d\zeta^2}\right)^k\le 2^{-k}.
\]

Choose a maximal set $\mathcal R$ in the unit ball of $V$ with
pairwise distances greater than $\zeta/2$. By maximality there is
some $v\in\mathcal R$ within $\zeta/2$ of $\Pi \mathcal K A$, giving
$\|\mathcal K A-v\|_2\le\zeta$. The balls in $V$ of radius $\zeta/4$ about
the points of $\mathcal R$ are
disjoint and lie in the ball of radius $1+\zeta/4$ about zero.
Comparing volumes gives $|\mathcal R|\le(1+4/\zeta)^{\dim V}$.
Thus, as $k=\lfloor d^{4/5}/16\rfloor$, for all sufficiently large $d$,
\[
 \frac1N\log|\mathcal R|
 \le 2^{-k}\log(1+4d^{1/10})
 \le \tfrac12 e^{-d^{3/4}}.\qedhere
\]
\end{proof}

\section{Nearby pairs and reflection}\label{sec:nearby-pairs}

We prove Lemma~\ref{lem:nearby-pairs}. To compare the observations in
Section~\ref{sec:opposite-observations} we need many pairs in
$H\times J$ at distance $O(\sqrt d)$, with a single reflection
exchanging the two sets of endpoints.

The two sites drawn from a common domino in
\eqref{eq:common-threshold} can be much farther apart than this.
Instead we compare their distances to $J$. The difference concentrates
around zero, and whenever the second site is in $J$ this difference
is the distance of the first site to $J$. Once we have found nearby
pairs, we group them by their displacement and use sums of first
endpoints to choose the reflection.

\begin{proof}[Proof of Lemma~\ref{lem:nearby-pairs}]
As in Section~\ref{subsec:common-threshold}, choose $D$ uniformly
from $\mathcal D$ and, given $D$, choose $x,y$ independently with
law $\pi_D$. Then $x$ is uniform on $T_L$ and by hypothesis
\[
 \mathbb P(x\in H,\ y\in J)=\mathbb E_D[\pi_D(H)\pi_D(J)]\ge\alpha.
\]
Since $\pi_D(H)+\pi_D(J)\le\pi_D(P)=1/2$, we have $0<\alpha\le1/16$.

We claim that at least $\alpha N/2$ sites $x\in H$ satisfy $f(x)\le k$, where
\[
 f(x)=\operatorname{dist}_{T_L}(x,J),\qquad
 k=\left\lceil 6\sqrt{d\log(2/\alpha)}\right\rceil.
\]
Given $D$, the difference $f(x)-f(y)$ has mean zero by symmetry.
When $y\in J$ this difference is exactly $f(x)$.

For $D=\{b,b+e_j\}$ we have
\[
 \pi_D(x)=\frac{w(x_j-3b_j)+w(x_j-3b_j-3)}6
           \prod_{\ell\ne j}\frac{w(x_\ell-3b_\ell)}3.
\]
Thus given $D$ all $2d$ coordinates of $x,y$ are independent.
Changing one coordinate within its support moves one site by at
most six steps, even for an interval crossing zero. By the triangle
inequality this changes $f(x)-f(y)$ by at most six. By Lemma~\ref{lem:bounded-differences},
\[
 \mathbb P\bigl(f(x)-f(y)>k\mid D\bigr)
 \le \exp\left(-\frac{2k^2}{2d\cdot 6^2}\right)\le\frac\alpha2.
\]
Averaging over $D$ gives
\[
 \frac1N|\{x\in H:f(x)\le k\}|
 \ge \mathbb P(x\in H,\ y\in J)-\mathbb P(f(x)-f(y)>k)
 \ge\frac\alpha2.
\]

Each such $x$ belongs to $H\cap(J-h)$ for some $h$ at distance at
most $k$ from zero. There are at most $(2d+1)^k$ possible $h$,
since each is a sum of $k$ terms from $\{0,\pm e_1,\ldots,\pm e_d\}$.
We can therefore fix $h$ with
\[
 |H\cap(J-h)|\ge\frac{\alpha N}{2(2d+1)^k}.
\]
Since $h$ has at most $k$ nonzero coordinates and $k<d$ for large $d$,
we can choose $i$ with $h_i=0$. Both ends of each pair now lie in
the same layer. To leave the intervening layers free for paths, keep
only the layers in a most frequent residue class. Thus choose $z$
modulo $12$ so that
\[
 W_0=\{x\in H\cap(J-h):x_i\equiv z\pmod{12}\}
 \quad\text{satisfies}\quad
 |W_0|\ge\frac{\alpha N}{24(2d+1)^k}.
\]

The set $W_0$ need not have a reflection symmetry. We seek a large
subset $W\subseteq W_0$ for which $R(W)=W+h$. Writing a point
reflection as $R(x)=u+h-x$, this is equivalent to $u-W=W$.
Thus whenever we keep $x$ we must also keep $u-x$. Counting
ordered pairs of points of $W_0$
by their sum gives
\[
 \sum_{u\in T_L}|W_0\cap(u-W_0)|=|W_0|^2.
\]
Choose $u$ so that $W=W_0\cap(u-W_0)$ has size at least $|W_0|^2/N$.
The map $x\mapsto u-x$ interchanges the two sets in this intersection,
so $u-W=W$. Moreover,
\[
 \frac{\log(N/|W|)}{\sqrt d\log d}
 \le\frac{2\log(24/\alpha)+2k\log(2d+1)}{\sqrt d\log d}
 \longrightarrow 12\sqrt{\log(2/\alpha)}.
\]
Since $k/\sqrt d\to6\sqrt{\log(2/\alpha)}$, we may take
$K=13\sqrt{\log(2/\alpha)}$ in \eqref{eq:pair-geometry}.
\end{proof}

\section{Why opposite observations are unlikely}\label{sec:opposite-observations}

We prove Lemma~\ref{lem:opposite-observations}, the last estimate
needed for the rarity of complete repetitions. Under the assumption
\eqref{eq:frequent-repetition}, Section~\ref{subsec:nearby-observations}
gives an event $\mathcal E$ with $\mu_L(\mathcal E\mid B)\ge4/5$
on which the observations lie on opposite sides of $t$ in a prescribed
order for at least nine tenths of the pairs. We shall show that under
the original law $\mu_L$ the event in \eqref{eq:opposite-observations}
has probability at most $\exp(-Ne^{-d^{2/3}})$ for \emph{every}
choice of pairs satisfying the hypotheses of the lemma.

We compare a configuration in $\mathcal E$ with one in $R\mathcal E$,
restricting both to the sites used by the observations. Many nearby
pairs of sites must change occupation in opposite directions.
A switching argument will show how each such pair contributes to
the increase in the product of the marginal probabilities when we
take intersection and union.

Fix $W,h,i,z,R$ as in \eqref{eq:pair-geometry}, with $W$ and $W+h$
disjoint subsets of one parity $P$, and fix $t\in[0,1]$.

We call the sites in $\Omega=\{u\in P:u_i\equiv z\pmod{12}\}$
\emph{terminals}.
Take $x\in W$. Since $x,R(x)\in\Omega$, the site $R(0)=x+R(x)$
is even and $R(0)_i\equiv 2z\pmod{12}$. Thus $R\Omega=\Omega$.
By \eqref{eq:local-observation}, both $\mathcal E$ and $R\mathcal E$
are determined by $\omega=I\cap\Omega$. Indeed they require
$U_x^{(i)}>t>U_{x+h}^{(i)}$ and $U_x^{(i)}<t<U_{x+h}^{(i)}$,
respectively, for at least $9|W|/10$ sites $x\in W$. We identify the
two events with families of subsets of $\Omega$ and write
\[
 \mathcal M_\Omega(\omega)=\mu_L(I\cap\Omega=\omega)
 =\frac{1}{Z_{T_L}(\lambda)}
   \sum_{\substack{I\in\Ind(T_L)\\ I\cap\Omega=\omega}}\lambda^{|I|}.
\]
Every $\mathcal M_\Omega(\omega)$ is positive since $\omega$ itself
is an independent set.

For $\omega\in\mathcal E$ and $\omega'\in R\mathcal E$ we shall prove
\begin{equation}\label{eq:terminal-gain}
 \log\frac{\mathcal M_\Omega(\omega\cap\omega')
           \mathcal M_\Omega(\omega\cup\omega')}
          {\mathcal M_\Omega(\omega)\mathcal M_\Omega(\omega')}
 \ge 2Ne^{-d^{2/3}}.
\end{equation}
Many pairs $\omega,\omega'$ can have the same intersection and
union. The four functions theorem will allow us to retain the
factor $e^{-2Ne^{-d^{2/3}}}$ when bounding
$\mu_L(\mathcal E)\mu_L(R\mathcal E)=\mu_L(\mathcal E)^2$.

In passing from $\omega$ to $\omega'$, the occupation decreases at
each $u\in\omega\setminus\omega'$ and increases at each
$v\in\omega'\setminus\omega$. We shall express the left side of
\eqref{eq:terminal-gain} as a sum with one term for each such pair
$(u,v)$. These sites need not be $x$ and $x+h$ themselves, as
each observation depends on several occupations. The next lemma
counts the nearby pairs forced by the reverse inequalities, allowing
for the possibility that several $x\in W$ give the same $(u,v)$.

\begin{lemma}[Opposite changes]\label{lem:opposite-changes}
For every $\omega\in\mathcal E$ and $\omega'\in R\mathcal E$ there
are at least $2|W|/(5d^2)$ distinct pairs
\[
 (u,v)\in(\omega\setminus\omega')\times(\omega'\setminus\omega)
 \quad\text{with}\quad
 u_i=v_i,\qquad \operatorname{dist}_{T_L}(u,v)\le K\sqrt d+4.
\]
\end{lemma}

How much does one pair contribute? Consider adding $u$ to a set of
occupied terminals, first with $v$ vacant and then with $v$ occupied.
We compare the two ratios of marginal probabilities, keeping all
other terminal occupations fixed. For distinct $u,v\in\Omega$ and
$\chi\subseteq\Omega\setminus\{u,v\}$ define
\begin{equation}\label{eq:terminal-interaction}
 \Delta_{u,v}\log\mathcal M_\Omega(\chi)
 =\log\frac{\mathcal M_\Omega(\chi)\mathcal M_\Omega(\chi\cup\{u,v\})}
                {\mathcal M_\Omega(\chi\cup\{u\})\mathcal M_\Omega(\chi\cup\{v\})}.
\end{equation}
This is the change in the log odds of occupying $u$ when $v$ changes
from vacant to occupied, given $I\cap(\Omega\setminus\{u,v\})=\chi$.
Indeed, for $v$ vacant the odds are
$\mathcal M_\Omega(\chi\cup\{u\})/\mathcal M_\Omega(\chi)$, and for
$v$ occupied we replace $\chi$ in this ratio by $\chi\cup\{v\}$.
Each pair in the sum has its own intermediate set $\chi$, so we
need a bound uniform in $\chi$.
Switching two configurations on a component of their symmetric
difference, as in van den Berg and Steif~\cite[proof of Theorem~2.4]{vBS},
relates the odds ratio to the probability that $u$ and $v$ are
connected in that difference. When $u_i=v_i$, taking two steps out of their layer at each end
adds just four edges to a shortest path and keeps its interior away
from all other terminals and their neighbours.

\begin{lemma}[Conditional interaction]\label{lem:conditional-interaction}
For all distinct $u,v\in\Omega$ and $\chi\subseteq\Omega\setminus\{u,v\}$,
we have $\Delta_{u,v}\log\mathcal M_\Omega(\chi)\ge0$. If $u_i=v_i$,
then
\[
 \Delta_{u,v}\log\mathcal M_\Omega(\chi)
 \ge\left(\frac{p}{(1+\lambda)^{2d}}\right)^{\operatorname{dist}_{T_L}(u,v)+3}.
\]
\end{lemma}

To pass from \eqref{eq:terminal-gain} to probabilities we use the
following form of the four functions theorem of Ahlswede and
Daykin~\cite[Theorem~1]{AD}.

\begin{lemma}[Four functions]\label{lem:four-functions}
Let $f_1,f_2,f_3,f_4$ be nonnegative functions on $2^\Omega$ with
\[
 f_1(S)f_2(T)\le f_3(S\cap T)f_4(S\cup T)
 \qquad(S,T\subseteq\Omega).
\]
Then $(\sum f_1)(\sum f_2)\le(\sum f_3)(\sum f_4)$, where each sum
is over all subsets of $\Omega$.
\end{lemma}

\begin{proof}[Deduction of Lemma~\ref{lem:opposite-observations} from Lemmas~\ref{lem:opposite-changes}--\ref{lem:four-functions}]
Fix $\omega\in\mathcal E$ and $\omega'\in R\mathcal E$. Enumerate
$\omega\setminus\omega'=\{u^{(1)},\ldots,u^{(m)}\}$ and
$\omega'\setminus\omega=\{v^{(1)},\ldots,v^{(n)}\}$. For $0\le a\le m$ and
$0\le b\le n$ put
\[
 \chi_{a,b}=(\omega\cap\omega')\cup\{u^{(j)}:1\le j\le a\}
                  \cup\{v^{(j)}:1\le j\le b\},\qquad
 F_{a,b}=\log\mathcal M_\Omega(\chi_{a,b}).
\]
The four corner sets are $\chi_{0,0}=\omega\cap\omega'$,
$\chi_{m,n}=\omega\cup\omega'$, $\chi_{m,0}=\omega$ and
$\chi_{0,n}=\omega'$. Thus the left side of \eqref{eq:terminal-gain}
telescopes in both indices as
\begin{align*}
 F_{0,0}+F_{m,n}-F_{m,0}-F_{0,n}
 &=\sum_{a=1}^m\sum_{b=1}^n
   (F_{a,b}-F_{a-1,b}-F_{a,b-1}+F_{a-1,b-1})\\
 &=\sum_{a=1}^m\sum_{b=1}^n
   \Delta_{u^{(a)},v^{(b)}}\log\mathcal M_\Omega(\chi_{a-1,b-1}).
\end{align*}
Each pair in Lemma~\ref{lem:opposite-changes} occurs exactly once.
The set $\chi_{a-1,b-1}$ prescribes the occupied terminals other
than $u^{(a)},v^{(b)}$ in the corresponding odds ratio. We apply
Lemma~\ref{lem:conditional-interaction} separately under each such
prescription. Thus we never require the paths for different pairs
to occur simultaneously, and they may overlap.
Each of the indicated pairs contributes at least
$(p/(1+\lambda)^{2d})^{K\sqrt d+7}$, and all other terms are
nonnegative. Since $1/p=1+d/q\le d^2$ and
$(1+\lambda)^{2d}\le e^{2q}\le d^{2C}$, the sum is at least
\[
 \frac{2|W|}{5d^2}
 \left(\frac{p}{(1+\lambda)^{2d}}\right)^{K\sqrt d+7}
 \ge \frac{2N}{5d^2}d^{-K\sqrt d-(2C+2)(K\sqrt d+7)}
 \ge 2Ne^{-d^{2/3}}.
\]
Here we used \eqref{eq:pair-geometry} and
$\sqrt d\log d=o(d^{2/3})$ for fixed $K,C$. This proves
\eqref{eq:terminal-gain}.

Apply Lemma~\ref{lem:four-functions} with
\[
 f_1=\mathcal M_\Omega\mathbf1_{\mathcal E},\qquad
 f_2=\mathcal M_\Omega\mathbf1_{R\mathcal E},\qquad
 f_3=\mathcal M_\Omega,\qquad
 f_4=e^{-2Ne^{-d^{2/3}}}\mathcal M_\Omega.
\]
Whenever $f_1(S)f_2(T)>0$ the required inequality is exactly
\eqref{eq:terminal-gain} with $\omega=S$ and $\omega'=T$.
Since $\mathcal M_\Omega$ sums to one and $R$ preserves $\mu_L$,
\[
 \mu_L(\mathcal E)^2=\mu_L(\mathcal E)\mu_L(R\mathcal E)
 \le e^{-2Ne^{-d^{2/3}}}.
\]
Taking square roots proves the lemma.
\end{proof}

\begin{proof}[Proof of Lemma~\ref{lem:four-functions}]
We show that summing out one coordinate preserves the hypothesis.
Fix $w\in\Omega$ and $S,T\subseteq\Omega\setminus\{w\}$.
Put $S_0=S$, $S_1=S\cup\{w\}$, and similarly for $T$. For $j=0,1$ write
\[
 a_j=f_1(S_j),\qquad b_j=f_2(T_j),\qquad
 c_j=f_3(S_j\cap T_j),\qquad d_j=f_4(S_j\cup T_j).
\]
The hypothesis gives
\[
 a_0b_0\le c_0d_0,\qquad a_1b_1\le c_1d_1,\qquad
 a_0b_1,\ a_1b_0\le c_0d_1.
\]
If $c_0d_1>0$, expanding $(c_0d_1-a_0b_1)(c_0d_1-a_1b_0)\ge0$
gives
\[
 a_0b_1+a_1b_0\le c_0d_1+\frac{a_0b_0a_1b_1}{c_0d_1}
 \le c_0d_1+c_1d_0.
\]
If $c_0d_1=0$, both cross terms vanish. Adding the diagonal bounds gives
\[
 (a_0+a_1)(b_0+b_1)\le(c_0+c_1)(d_0+d_1).
\]
This is the hypothesis on $2^{\Omega\setminus\{w\}}$ for the functions
$U\mapsto f_j(U)+f_j(U\cup\{w\})$, $1\le j\le4$. Iterating over
all coordinates proves the lemma.
\end{proof}

\begin{proof}[Proof of Lemma~\ref{lem:opposite-changes}]
Fix $\omega\in\mathcal E$ and $\omega'\in R\mathcal E$. We can
evaluate the observations on $I=\omega$ and $I'=\omega'$ since
they use only occupations in $\Omega$. By
\eqref{eq:opposite-observations} and its reflection, each of the
two sets of inequalities
\[
 U_x^{(i)}(I)>t>U_{x+h}^{(i)}(I),\qquad
 U_x^{(i)}(I')<t<U_{x+h}^{(i)}(I')
\]
holds for at least $9|W|/10$ sites $x\in W$. Thus both hold for
at least $4|W|/5$ sites. For each such $x$, in passing from $I$ to
$I'$ the observation at $x$ decreases and the one at $x+h$ increases.
Some occupation used by $U_x^{(i)}$ must therefore decrease, since
otherwise $U_x^{(i)}$ could only increase or stay constant. Likewise
some occupation used by $U_{x+h}^{(i)}$ must increase. By
\eqref{eq:local-observation} we can thus choose
$(u,v)\in(\omega\setminus\omega')\times(\omega'\setminus\omega)$ with
\begin{equation}\label{eq:opposed-sites}
 \operatorname{dist}_{T_L}(u,x)\le2,\qquad
 \operatorname{dist}_{T_L}(v,x+h)\le2,\qquad
 u_i=x_i=(x+h)_i=v_i.
\end{equation}
Thus $u_i=v_i$ and by \eqref{eq:opposed-sites} and \eqref{eq:pair-geometry}
$\operatorname{dist}_{T_L}(u,v)\le 2+\operatorname{dist}_{T_L}(0,h)+2
\le K\sqrt d+4$.

For fixed $u$, the site $x$ lies within distance two of $u$ and has
the same parity and $i$th coordinate as $u$. Hence
\[
 x-u\in\{0\}\cup\{\pm2e_j:j\ne i\}
       \cup\{\pm e_j\pm e_k:j<k,\ j,k\ne i\}.
\]
Thus at most $1+2(d-1)+4\binom{d-1}{2}=1+2(d-1)^2\le2d^2$ sites
$x$ can give the same $u$. The chosen pairs have at least
$(4|W|/5)/(2d^2)=2|W|/(5d^2)$ distinct first entries.
\end{proof}

\begin{proof}[Proof of Lemma~\ref{lem:conditional-interaction}]
Fix $u,v,\chi$ as in the lemma. We first express the interaction
in terms of a connection probability. This gives nonnegativity for
every pair. For a pair in the same layer we then construct one
path whose probability of being present gives the required lower
bound uniformly in $\chi$.

Take independent samples $I,I'$ from
$\mu_L$ and write $u\leftrightarrow v$ if $u$ and $v$ are connected
in the subgraph of $T_L$ induced by $I\triangle I'$. Consider the events
\[
 \begin{alignedat}{2}
 \mathcal A&=\{I\cap\Omega=\chi\cup\{u,v\},&\quad I'\cap\Omega&=\chi\},\\
 \mathcal B&=\{I\cap\Omega=\chi\cup\{u\},&\quad I'\cap\Omega&=\chi\cup\{v\}\}.
 \end{alignedat}
\]
We claim that $\mathbb P(\mathcal B)=\mathbb P(\mathcal A\cap\{u\nleftrightarrow v\})$.
By independence, \eqref{eq:terminal-interaction} and $-\log r\ge1-r$ for
$0<r\le1$, the claim gives
\begin{equation}\label{eq:interaction-connection}
 \Delta_{u,v}\log\mathcal M_\Omega(\chi)
 =\log\frac{\mathbb P(\mathcal A)}{\mathbb P(\mathcal B)}
 =-\log\mathbb P(u\nleftrightarrow v\mid\mathcal A)
 \ge\mathbb P(u\leftrightarrow v\mid\mathcal A).
\end{equation}

To see the claim, observe that along every path in $I\triangle I'$
the vertices alternate
between $I\setminus I'$ and $I'\setminus I$. As $u,v$ have the same
parity, they must be in different components on $\mathcal B$.
Thus on both $\mathcal B$ and $\mathcal A\cap\{u\nleftrightarrow v\}$
the component $S$ of $v$ in $I\triangle I'$ satisfies $S\cap\Omega=\{v\}$,
as the samples agree on $\Omega\setminus\{u,v\}$. Interchange the
occupations on $S$ by the map
\[
 (I,I')\longmapsto(I\triangle S,I'\triangle S).
\]
There is no edge from $S$ to $(I\triangle I')\setminus S$ by
definition of $S$, or to $I\cap I'$ since neither $I$ nor $I'$
contains an edge. Thus both images are independent sets. The map
preserves $I\triangle I'$, hence $S$, and the weight $\lambda^{|I|+|I'|}$.
It is therefore a weight-preserving involution interchanging the two
events, proving the claim.

Now suppose $u_i=v_i$. By \eqref{eq:interaction-connection} it
suffices to give a lower bound on the probability of a path from
$u$ to $v$ in $I\triangle I'$ given $\mathcal A$.
A shortest path $u=x_0,\ldots,x_r=v$ in $T_L$ stays in their layer,
since deleting all steps parallel to $e_i$ would still give a walk
from $u$ to $v$. Consider the path
\[
 u,\quad u+e_i,\quad x_0+2e_i,\ \ldots,\ x_r+2e_i,\quad v+e_i,\quad v.
\]
Let $\Gamma$ be the set of its $r+3$ internal vertices. As $12\mid L$,
their $i$th coordinates are congruent to $z+1$ or $z+2$ modulo $12$.
Thus $\Gamma\cap\Omega=\varnothing$ and the only edges from $\Gamma$
to $\Omega$ are $\{u+e_i,u\}$ and $\{v+e_i,v\}$.
On $\mathcal A$ it suffices to require
\[
 \Gamma\cap P\subseteq I,\qquad \Gamma\setminus P\subseteq I'.
\]
Indeed, each path edge then has one endpoint in $I$ and one in $I'$.
Neither endpoint can belong to both sets, so the entire path lies
in $I\triangle I'$.

We now estimate the probability of these requirements in the two
configurations separately. In each configuration we want to occupy
sites of just one parity, so it suffices to make their neighbours
vacant and then occupy the sites independently.
For any set $F\subseteq T_L$, write $N(F)=\bigcup_{x\in F}N(x)$.
Suppose
$F\subseteq T_L\setminus\Omega$ consists of sites of one parity.
For any $\omega\subseteq\Omega$ with $N(F)\cap\omega=\varnothing$ we have
\begin{align*}
 \mu_L(F\subseteq I\mid I\cap\Omega=\omega)
 &=p^{|F|}\mu_L(I\cap N(F)=\varnothing\mid I\cap\Omega=\omega)\\
 &\ge p^{|F|}(1-p)^{|N(F)|}
 \ge\left(\frac{p}{(1+\lambda)^{2d}}\right)^{|F|}.
\end{align*}
Indeed, given the terminal occupations and all occupations on one
parity, the available sites outside $\Omega$ on the other parity
are occupied independently with probability $p$. Conditioning on the
parity opposite to $F$ gives the equality. Conditioning on the parity
of $F$ gives the first inequality, as every terminal in $N(F)$ is vacant.
Finally, $|N(F)|\le2d|F|$ and $1-p=1/(1+\lambda)$.

The event $\mathcal A$ fixes the two terminal sets separately, so
the samples remain independent given $\mathcal A$. In $I$ we
take $F=\Gamma\cap P$ and $\omega=\chi\cup\{u,v\}$, so $F$ and
$\omega$ have the same parity. In $I'$ we take $F=\Gamma\setminus P$
and $\omega=\chi$, as $N(\Gamma)\cap\Omega=\{u,v\}$. Multiplying
the two bounds and using \eqref{eq:interaction-connection} gives
\[
 \Delta_{u,v}\log\mathcal M_\Omega(\chi)
 \ge\mathbb P(u\leftrightarrow v\mid\mathcal A)
 \ge\left(\frac{p}{(1+\lambda)^{2d}}\right)^{r+3}.\qedhere
\]
\end{proof}

\clearpage
\pdfbookmark[0]{References}{references}

\end{document}